\documentclass[11pt,article]{amsart}
\usepackage{graphicx} 
\usepackage{amsmath, amssymb, amsthm}
\usepackage{adjustbox}
\usepackage{mathtools}              
\usepackage{float}
\usepackage{tikz}
\usetikzlibrary{arrows.meta}

\usepackage{biblatex}
\newif\ifclean
\cleanfalse

\usepackage{amsmath}
\usepackage{amsfonts}
\usepackage{amssymb}
\usepackage{amscd}
\usepackage{color}
\usepackage{xcolor}
\usepackage{hyperref}
\usepackage{mathrsfs}
\usepackage{eucal}
\usepackage{upgreek}
\usepackage[makeroom]{cancel}
\usepackage[normalem]{ulem}
\usepackage{array}
\usepackage{verbatim}
\usepackage{mathtools}
\usepackage{stmaryrd}

\usepackage[inline]{enumitem}

\usepackage{xy}
\xyoption{all}
\usepackage{tikz-cd}

\newcommand{\nc}{\newcommand}

\nc{\md}{\operatorname{-}}

\nc{\CC}{{\mathbb{C}}}
\nc{\DD}{{\mathbb{D}}}
\nc{\LL}{{\mathbb{L}}}
\nc{\FF}{{\mathbb{F}}}
\nc{\RR}{{\mathbb{R}}}
\renewcommand{\P}{{\mathbb{P}}}
\nc{\OO}{{\mathbb{O}}}

\nc{\QQ}{{\mathbb{Q}}}
\nc{\ZZ}{{\mathbb{Z}}}
\nc{\Z}{{\mathbb{Z}}}

\nc{\cA}{{\mathcal{A}}}
\nc{\cB}{{\mathcal{B}}}
\nc{\cBstd}{{\cB^{\rm std}}}
\nc{\cC}{{\mathcal{C}}}
\nc{\cD}{{\mathcal{D}}}
\nc{\cE}{{\mathcal{E}}}
\nc{\cF}{{\mathcal{F}}}
\nc{\cG}{{\mathcal{G}}}
\nc{\cH}{{\mathcal{H}}}
\nc{\cI}{{\mathcal{I}}}
\nc{\cJ}{{\mathcal{J}}}
\nc{\cK}{{\mathcal{K}}}
\nc{\cKstd}{{\cK^{\rm std}}}
\nc{\cL}{{\mathcal{L}}}
\nc{\cM}{{\mathcal{M}}}
\nc{\cN}{{\mathcal{N}}}
\nc{\cO}{{\mathcal{O}}}
\nc{\cP}{{\mathcal{P}}}
\nc{\cQ}{{\mathcal{Q}}}
\nc{\cR}{{\mathcal{R}}}
\nc{\cS}{{\mathcal{S}}}
\nc{\cT}{{\mathcal{T}}}
\nc{\cU}{{\mathcal{U}}}
\nc{\cV}{{\mathcal{V}}}
\nc{\cW}{{\mathcal{W}}}
\nc{\cX}{{\mathcal{X}}}
\nc{\cY}{{\mathcal{Y}}}
\nc{\cZ}{{\mathcal{Z}}}

\nc{\rc}{{\mathrm{c}}}
\nc{\rd}{{\mathrm{d}}}
\nc{\rf}{{\mathrm{f}}}
\nc{\rh}{{\mathrm{h}}}
\nc{\rrm}{{\mathrm{m}}}
\nc{\rs}{{\mathrm{s}}}
\nc{\rch}{{\mathrm{ch}}}
\nc{\rtd}{{\mathrm{td}}}

\nc{\rA}{{\mathrm{A}}}
\nc{\rB}{{\mathrm{B}}}
\nc{\rC}{{\mathrm{C}}}
\nc{\rD}{{\mathrm{D}}}
\nc{\rE}{{\mathrm{E}}}
\nc{\rF}{{\mathrm{F}}}
\nc{\rG}{{\mathrm{G}}}
\nc{\rH}{{\mathrm{H}}}
\nc{\rI}{{\mathrm{I}}}
\nc{\rJ}{{\mathrm{J}}}
\nc{\rK}{{\mathrm{K}}}
\nc{\rL}{{\mathrm{L}}}
\nc{\rM}{{\mathrm{M}}}
\nc{\rN}{{\mathrm{N}}}
\nc{\rO}{{\mathrm{O}}}
\nc{\rP}{{\mathrm{P}}}
\nc{\rQ}{{\mathrm{Q}}}
\nc{\rR}{{\mathrm{R}}}
\nc{\rS}{{\mathrm{S}}}
\nc{\rT}{{\mathrm{T}}}
\nc{\rU}{{\mathrm{U}}}
\nc{\rV}{{\mathrm{V}}}
\nc{\rW}{{\mathrm{W}}}
\nc{\rX}{{\mathrm{X}}}
\nc{\rY}{{\mathrm{Y}}}
\nc{\rZ}{{\mathrm{Z}}}

\nc{\bA}{{\mathbf{A}}}
\nc{\bB}{{\mathbf{B}}}
\nc{\bC}{{\mathbf{C}}}
\nc{\bD}{{\mathbf{D}}}
\nc{\bE}{{\mathbf{E}}}
\nc{\bF}{{\mathbf{F}}}
\nc{\bG}{{\mathbf{G}}}
\nc{\bH}{{\mathbf{H}}}
\nc{\bI}{{\mathbf{I}}}
\nc{\bJ}{{\mathbf{J}}}
\nc{\bK}{{\mathbf{K}}}
\nc{\bL}{{\mathbf{L}}}
\nc{\bM}{{\mathbf{M}}}
\nc{\bN}{{\mathbf{N}}}
\nc{\bO}{{\mathbf{O}}}
\nc{\bP}{{\mathbf{P}}}
\nc{\bQ}{{\mathbf{Q}}}
\nc{\bR}{{\mathbf{R}}}
\nc{\bS}{{\mathbf{S}}}
\nc{\bT}{{\mathbf{T}}}
\nc{\bU}{{\mathbf{U}}}
\nc{\bV}{{\mathbf{V}}}
\nc{\bW}{{\mathbf{W}}}
\nc{\bX}{{\mathbf{X}}}
\nc{\bY}{{\mathbf{Y}}}
\nc{\bZ}{{\mathbf{Z}}}

\nc{\ba}{{\mathbf{a}}}
\nc{\bb}{{\mathbf{b}}}
\nc{\bc}{{\mathbf{c}}}
\nc{\bd}{{\mathbf{d}}}
\nc{\be}{{\mathbf{e}}}
\nc{\bg}{{\mathbf{g}}}
\nc{\bh}{{\mathbf{h}}}
\nc{\bi}{{\mathbf{i}}}
\nc{\bj}{{\mathbf{j}}}
\nc{\bk}{{\mathbf{k}}}
\nc{\bl}{{\mathbf{l}}}
\nc{\bm}{{\mathbf{m}}}
\nc{\bn}{{\mathbf{n}}}
\nc{\bo}{{\mathbf{o}}}
\nc{\bp}{{\mathbf{p}}}
\nc{\bq}{{\mathbf{q}}}
\nc{\br}{{\mathbf{r}}}
\nc{\bs}{{\mathbf{s}}}
\nc{\bt}{{\mathbf{t}}}
\nc{\bu}{{\mathbf{u}}}
\nc{\bv}{{\mathbf{v}}}
\nc{\bw}{{\mathbf{w}}}
\nc{\bx}{{\mathbf{x}}}
\nc{\by}{{\mathbf{y}}}
\nc{\bz}{{\mathbf{z}}}

\nc{\fA}{{\mathfrak{A}}}
\nc{\fB}{{\mathfrak{B}}}
\nc{\fC}{{\mathfrak{C}}}
\nc{\fD}{{\mathcal{D}}}
\nc{\fE}{{\mathfrak{E}}}
\nc{\fF}{{\mathfrak{F}}}
\nc{\fG}{{\mathfrak{G}}}
\nc{\fH}{{\mathfrak{H}}}
\nc{\fI}{{\mathfrak{I}}}
\nc{\fJ}{{\mathfrak{J}}}
\nc{\fK}{{\mathfrak{K}}}
\nc{\fL}{{\mathfrak{L}}}
\nc{\fM}{{\mathfrak{M}}}
\nc{\fN}{{\mathfrak{N}}}
\nc{\fO}{{\mathfrak{O}}}
\nc{\fP}{{\mathfrak{P}}}
\nc{\fQ}{{\mathfrak{Q}}}
\nc{\fR}{{\mathfrak{R}}}
\nc{\fS}{{\mathfrak{S}}}
\nc{\fT}{{\mathfrak{T}}}
\nc{\fU}{{\mathfrak{U}}}
\nc{\fV}{{\mathfrak{V}}}
\nc{\fW}{{\mathfrak{W}}}
\nc{\fX}{{\mathfrak{X}}}
\nc{\fY}{{\mathfrak{Y}}}
\nc{\fZ}{{\mathfrak{Z}}}

\nc{\fa}{{\mathfrak{a}}}
\nc{\fb}{{\mathfrak{b}}}
\nc{\fc}{{\mathfrak{c}}}
\nc{\fd}{{\mathfrak{d}}}
\nc{\fe}{{\mathfrak{e}}}
\nc{\ff}{{\mathfrak{f}}}
\nc{\fg}{{\mathfrak{g}}}
\nc{\fh}{{\mathfrak{h}}}
\nc{\fj}{{\mathfrak{j}}}
\nc{\fk}{{\mathfrak{k}}}
\nc{\fl}{{\mathfrak{l}}}
\nc{\fm}{{\mathfrak{m}}}
\nc{\fn}{{\mathfrak{n}}}
\nc{\fo}{{\mathfrak{o}}}
\nc{\fp}{{\mathfrak{p}}}
\nc{\fq}{{\mathfrak{q}}}
\nc{\fr}{{\mathfrak{r}}}
\nc{\fs}{{\mathfrak{s}}}
\nc{\ft}{{\mathfrak{t}}}
\nc{\fu}{{\mathfrak{u}}}
\nc{\fv}{{\mathfrak{v}}}
\nc{\fw}{{\mathfrak{w}}}
\nc{\fx}{{\mathfrak{x}}}
\nc{\fy}{{\mathfrak{y}}}
\nc{\fz}{{\mathfrak{z}}}

\nc{\sA}{{\mathsf{A}}}
\nc{\sB}{{\mathsf{B}}}
\nc{\sC}{{\mathsf{C}}}
\nc{\sD}{{\mathsf{D}}}
\nc{\sE}{{\mathsf{E}}}
\nc{\sF}{{\mathsf{F}}}
\nc{\sG}{{\mathsf{G}}}
\nc{\sH}{{\mathsf{H}}}
\nc{\sI}{{\mathsf{I}}}
\nc{\sJ}{{\mathsf{J}}}
\nc{\sK}{{\mathsf{K}}}
\nc{\sL}{{\mathsf{L}}}
\nc{\sM}{{\mathsf{M}}}
\nc{\sN}{{\mathsf{N}}}
\nc{\sO}{{\mathsf{O}}}
\nc{\sP}{{\mathsf{P}}}
\nc{\sQ}{{\mathsf{Q}}}
\nc{\sR}{{\mathsf{R}}}
\nc{\sS}{{\mathsf{S}}}
\nc{\sT}{{\mathsf{T}}}
\nc{\sU}{{\mathsf{U}}}
\nc{\sV}{{\mathsf{V}}}
\nc{\sW}{{\mathsf{W}}}
\nc{\sX}{{\mathsf{X}}}
\nc{\sY}{{\mathsf{Y}}}
\nc{\sZ}{{\mathsf{Z}}}

\nc{\sa}{{\mathsf{a}}}
\nc{\sd}{{\mathsf{d}}}
\nc{\se}{{\mathsf{e}}}
\nc{\sg}{{\mathsf{g}}}
\nc{\sh}{{\mathsf{h}}}
\nc{\si}{{\mathsf{i}}}
\nc{\sj}{{\mathsf{j}}}
\nc{\sk}{{\mathsf{k}}}
\nc{\sm}{{\mathsf{m}}}
\nc{\sn}{{\mathsf{n}}}
\nc{\so}{{\mathsf{o}}}
\nc{\sq}{{\mathsf{q}}}
\nc{\sr}{{\mathsf{r}}}
\nc{\st}{{\mathsf{t}}}
\nc{\su}{{\mathsf{u}}}
\nc{\sv}{{\mathsf{v}}}
\nc{\sw}{{\mathsf{w}}}
\nc{\sx}{{\mathsf{x}}}
\nc{\sy}{{\mathsf{y}}}
\nc{\sz}{{\mathsf{z}}}

\nc{\oA}{{\overline{A}}}
\nc{\oB}{{\overline{B}}}
\nc{\oC}{{\overline{C}}}
\nc{\oD}{{\overline{D}}}
\nc{\oE}{{\overline{E}}}
\nc{\oF}{{\overline{F}}}
\nc{\oG}{{\overline{G}}}
\nc{\oH}{{\overline{H}}}
\nc{\oI}{{\overline{I}}}
\nc{\oJ}{{\overline{J}}}
\nc{\oK}{{\overline{K}}}
\nc{\oL}{{\overline{L}}}
\nc{\oM}{{\overline{M}}}
\nc{\oN}{{\overline{N}}}
\nc{\oO}{{\overline{O}}}
\nc{\oP}{{\overline{P}}}
\nc{\oQ}{{\overline{Q}}}
\nc{\oR}{{\overline{R}}}
\nc{\oS}{{\overline{S}}}
\nc{\oT}{{\overline{T}}}
\nc{\oU}{{\overline{U}}}
\nc{\oV}{{\overline{V}}}
\nc{\oW}{{\overline{W}}}
\nc{\oX}{{\overline{X}}}
\nc{\oY}{{\overline{Y}}}
\nc{\oZ}{{\overline{Z}}}

\nc{\oa}{{\overline{a}}}
\nc{\ob}{{\overline{b}}}
\nc{\oc}{{\overline{c}}}
\nc{\od}{{\overline{d}}}
\nc{\of}{{\overline{f}}}
\nc{\og}{{\overline{g}}}
\nc{\oh}{{\overline{h}}}
\nc{\oi}{{\overline{i}}}
\nc{\oj}{{\overline{j}}}
\nc{\ok}{{\overline{k}}}
\nc{\ol}{{\overline{l}}}
\nc{\om}{{\overline{m}}}
\nc{\on}{{\overline{n}}}
\nc{\oo}{{\overline{o}}}
\nc{\op}{{\overline{p}}}
\nc{\oq}{{\overline{q}}}
\nc{\os}{{\overline{s}}}
\nc{\ot}{{\overline{t}}}
\nc{\ou}{{\overline{u}}}
\nc{\ov}{{\overline{v}}}
\nc{\ow}{{\overline{w}}}
\nc{\ox}{{\overline{x}}}
\nc{\oy}{{\overline{y}}}
\nc{\oz}{{\overline{z}}}

\nc{\tA}{{\tilde{A}}}
\nc{\tB}{{\tilde{B}}}
\nc{\tC}{{\tilde{C}}}
\nc{\tD}{{\tilde{D}}}
\nc{\tE}{{\tilde{E}}}
\nc{\tF}{{\tilde{F}}}
\nc{\tG}{{\tilde{G}}}
\nc{\tH}{{\tilde{H}}}
\nc{\tI}{{\tilde{I}}}
\nc{\tJ}{{\tilde{J}}}
\nc{\tK}{{\tilde{K}}}
\nc{\tL}{{\tilde{L}}}
\nc{\tM}{{\tilde{M}}}
\nc{\tN}{{\tilde{N}}}
\nc{\tO}{{\tilde{O}}}
\nc{\tP}{{\tilde{P}}}
\nc{\tQ}{{\tilde{Q}}}
\nc{\tR}{{\tilde{R}}}
\nc{\tS}{{\tilde{S}}}
\nc{\tT}{{\tilde{T}}}
\nc{\tU}{{\tilde{U}}}
\nc{\tV}{{\tilde{V}}}
\nc{\tW}{{\tilde{W}}}
\nc{\tX}{{\tilde{X}}}
\nc{\tY}{{\tilde{Y}}}
\nc{\tZ}{{\tilde{Z}}}

\nc{\tfD}{{\tilde{\fD}}}
\nc{\tcA}{{\tilde{\cA}}}
\nc{\tcB}{{\tilde{\cB}}}
\nc{\tcC}{{\tilde{\cC}}}
\nc{\tcD}{{\tilde{\cD}}}
\nc{\tcE}{{\tilde{\cE}}}
\nc{\tcF}{{\tilde{\cF}}}
\nc{\tcM}{{\tilde{\cM}}}
\nc{\tcP}{{\tilde{\cP}}}
\nc{\tcT}{{\tilde{\cT}}}

\nc{\ta}{{\tilde{a}}}
\nc{\tb}{{\tilde{b}}}
\nc{\tc}{{\tilde{c}}}
\nc{\td}{{\tilde{d}}}
\nc{\te}{{\tilde{e}}}
\nc{\tf}{{\tilde{f}}}
\nc{\tg}{{\tilde{g}}}
\nc{\ti}{{\tilde{\imath}}}
\nc{\tj}{{\tilde{j}}}
\nc{\tk}{{\tilde{k}}}
\nc{\tl}{{\tilde{l}}}
\nc{\tm}{{\tilde{m}}}
\nc{\tn}{{\tilde{n}}}
\nc{\tp}{{\tilde{p}}}
\nc{\tq}{{\tilde{q}}}
\nc{\tr}{{\tilde{r}}}
\nc{\ts}{{\tilde{s}}}
\nc{\tu}{{\tilde{u}}}
\nc{\tv}{{\tilde{v}}}
\nc{\tw}{{\tilde{w}}}
\nc{\tx}{{\tilde{x}}}
\nc{\ty}{{\tilde{y}}}
\nc{\tz}{{\tilde{z}}}

\nc{\hA}{{\hat{A}}}
\nc{\hB}{{\hat{B}}}
\nc{\hC}{{\hat{C}}}
\nc{\hD}{{\hat{D}}}
\nc{\hE}{{\hat{E}}}
\nc{\hF}{{\hat{F}}}
\nc{\hG}{{\hat{G}}}
\nc{\hH}{{\hat{H}}}
\nc{\hI}{{\hat{I}}}
\nc{\hJ}{{\hat{J}}}
\nc{\hK}{{\hat{K}}}
\nc{\hL}{{\hat{L}}}
\nc{\hM}{{\hat{M}}}
\nc{\hN}{{\hat{N}}}
\nc{\hO}{{\hat{O}}}
\nc{\hP}{{\hat{P}}}
\nc{\hQ}{{\hat{Q}}}
\nc{\hR}{{\hat{R}}}
\nc{\hS}{{\hat{S}}}
\nc{\hT}{{\hat{T}}}
\nc{\hU}{{\hat{U}}}
\nc{\hV}{{\hat{V}}}
\nc{\hW}{{\hat{W}}}
\nc{\hX}{{\widehat{X}}}
\nc{\hY}{{\hat{Y}}}
\nc{\hZ}{{\hat{Z}}}

\nc{\ha}{{\hat{a}}}
\nc{\hb}{{\hat{b}}}
\nc{\hc}{{\hat{c}}}
\nc{\hd}{{\hat{d}}}
\nc{\he}{{\hat{e}}}
\nc{\hg}{{\hat{g}}}
\nc{\hh}{{\hat{h}}}
\nc{\hi}{{\hat{i}}}
\nc{\hj}{{\hat{j}}}
\nc{\hk}{{\hat{k}}}
\nc{\hl}{{\hat{l}}}
\nc{\hm}{{\hat{m}}}
\nc{\hn}{{\hat{n}}}
\nc{\ho}{{\hat{o}}}
\nc{\hp}{{\hat{p}}}
\nc{\hq}{{\hat{q}}}
\nc{\hr}{{\hat{r}}}
\nc{\hs}{{\hat{s}}}
\nc{\hu}{{\hat{u}}}
\nc{\hv}{{\hat{v}}}
\nc{\hw}{{\hat{w}}}
\nc{\hx}{{\hat{x}}}
\nc{\hy}{{\hat{y}}}
\nc{\hz}{{\hat{z}}}

\nc{\hcC}{{\widehat{\cC}}}
\nc{\hcT}{{\widehat{\cT}}}

\nc{\eps}{\upepsilon}
\nc{\lan}{\big\langle}
\nc{\ran}{\big\rangle}
\nc{\kk}{{\Bbbk}}
\nc{\io}{\upiota}
\nc{\Kr}{\mathsf{Kr}}
\nc{\cKr}{\mathcal{K}\!\mathit{r}}

\nc{\Dm}{\bD^{-}}
\nc{\Db}{\bD^{\mathrm{b}}}
\nc{\Dbc}{\bD^{\mathrm{b}}_{\mathrm{c}}}
\nc{\Dp}{\bD^{\mathrm{perf}}}
\nc{\Dperf}{\bD^{\mathrm{perf}}}
\nc{\Dqc}{\bD_{\mathrm{qc}}}
\nc{\Du}{\bD}
\nc{\Dsing}{\bD^{\mathrm{sg}}}
\nc{\Dg}{\bD^{\mathrm{sg}}}

\def\ol{\overline}

\nc{\Cn}{\cC_{\mathrm{node}}}
\nc{\Dfd}[1]{\bD_{\mathrm{fd}}(#1)}

\newcommand{\Perf}{{\mathrm{Perf}}}
\newcommand{\dgPerf}{\mathrm{Perf}}

\def\bw#1#2{\textstyle{\bigwedge\hskip-0.9mm^{#1}}\hskip0.2mm{#2}}

\nc{\xrightiso}[1]{ \xrightarrow[{\ \raisebox{0.5ex}[0ex][0ex]{$\sim$}\ }]{#1} }

\nc{\thick}{\mathbf{thick}}

\DeclareMathOperator{\Hom}{\mathrm{Hom}}

\DeclareMathOperator{\End}{\mathrm{End}}

\DeclareMathOperator{\cHom}{\mathcal{H}\mathit{om}}

\DeclareMathOperator{\CHom}{\mathcal{H}\mathit{om}}

\DeclareMathOperator{\Coh}{\mathrm{Coh}}

\DeclareMathOperator{\Cone}{\mathrm{Cone}}

\DeclareMathOperator{\id}{\mathrm{id}}

\DeclareMathOperator{\colim}{\mathrm{colim}}

\theoremstyle{plain}

\newtheorem{theorem}{Theorem}[section]
\newtheorem{conjecture}[theorem]{Conjecture}

\newtheorem{lemma}[theorem]{Lemma}
\newtheorem{proposition}[theorem]{Proposition}
\newtheorem{corollary}[theorem]{Corollary}

\newtheorem*{theorem*}{Theorem}

\theoremstyle{definition}

\newtheorem{definition}[theorem]{Definition}

\newtheorem{example}[theorem]{Example}

\theoremstyle{remark}

\newtheorem{remark}[theorem]{Remark}

\numberwithin{equation}{section} 

\ifclean
\newcommand{\ftn}[1]{}

\else
\newcommand{\ftn}[1]{\footnote{#1}}

\fi

\newcommand{\iso}{\simeq}

\usepackage{microtype}  
\newcommand{\BimK}{\varphi_{KL}}
\newcommand{\BimE}{\varphi_E}

\title{A crepant categorical resolution for simple normal crossing varieties}
\author{BRAIS GERPE VILAS AND GEORGII SHUKLIN}

\begin{document}
\maketitle
\begin{abstract}
   For any simple normal crossing variety $X$, we construct a crepant categorical resolution $\pi^*:\operatorname{Perf}(X)\to \mathcal D$.  We endow $\mathcal D$ with a $t$-structure such that $\pi_*:\mathcal D \to \mathbf{D}^{\rm b}(X)$ becomes $t$-exact. We deduce that $\pi_*$ is a Verdier localization and describe its kernel; this can be regarded as a noncommutative version of the Bondal--Orlov conjecture for snc varieties. For linear categories $\cT$ over a Gorenstein base $X$, we introduce a condition that guarantees the existence of the relative Serre functor and show that $S_{rel}\simeq S_\cT S_X^{-1}$.  Finally, we discuss the Serre functors of the crepant categorical resolution $\cD$.
\end{abstract}

\tableofcontents

\section{Introduction}

Categorical resolutions were introduced as a framework for crepant resolutions in situations where geometric crepant resolutions do not exist, and in connection with the conjecture of Bondal--Orlov and Kawamata (\cite{bondal2002derived}, \cite{kawamata2002d}) that different crepant resolutions should be derived equivalent. In this context, one observes that a resolution of singularities $\pi\colon \widetilde{X}\to X$ gives rise to the following diagram 
   
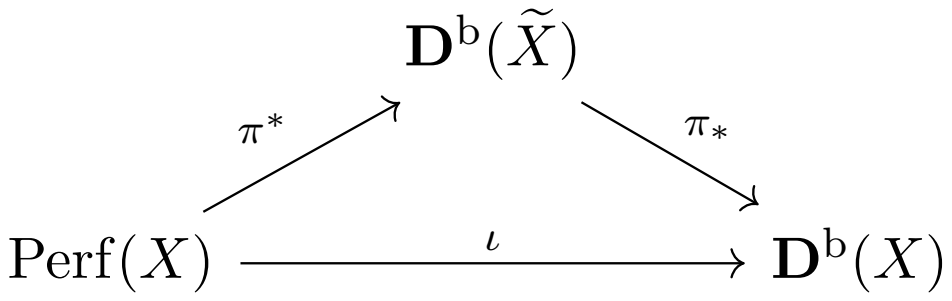
\begin{center}
   \begin{tikzcd}
                         & {\Db(\widetilde{X})} \arrow[rd, "\pi_\ast"] &    \\
{\Perf(X)} \arrow[ru, "\pi^{\ast}"] \arrow[rr,"\iota"] &               & {\Db(X)}
\end{tikzcd}
\end{center}
where $\pi_\ast\circ\pi^\ast\simeq\iota$ if $X$ has rational singularities. This motivated Kuznetsov's definition of a categorical resolution \cite{kuznetsov2008lefschetz}:
\begin{definition}
\label{def: categorical resolution}
   A categorical resolution of a proper variety $X$ is a dg-enhanced triangulated category $\cD$ together with functors $\pi^\ast\colon\Perf(X)\to\cD$ and $\pi_\ast\colon\cD\to\Db(X)$
satisfying the following conditions:
\begin{enumerate}
    \item ($\pi^\ast$, $\pi_{\ast}$) is an adjoint pair, in the sense that
    $$\Hom_\cD(\pi^\ast(-),-)\simeq\Hom_{\Db(X)}(\iota(-),\pi_\ast(-))$$
    as quasi-functors on $\Perf(X)^{op}\otimes\cD$. 
    \item $\pi_\ast\circ\pi^\ast\simeq \iota$, so $\pi^\ast$ is fully faithful. 
    \item $\cD$ is smooth and proper.
\end{enumerate}
\end{definition}
Later, Kuznetsov and Lunts showed in \cite{kuznetsov2015categorical} that, within this setup, categorical resolutions also exist for irrational singularities, and gave a method to construct them, on which this work relies. In this work, we construct a categorical resolution of simple normal crossing varieties and show that it has good properties. By a \emph{simple normal crossing (snc) variety} we mean a proper variety $X$ that locally looks like a simple normal crossing divisor in a smooth ambient variety.

Beyond existence, many natural questions about categorical resolutions arise, and crepancy is one of the most important ones. There are three notions of crepancy: weak crepancy (Definition~\ref{def: weak crepancy}) and strong crepancy (Definition~\ref{def: strong crepancy}), introduced by Kuznetsov in \cite{kuznetsov2008lefschetz}, and fair crepancy (Definition~\ref{def: fair crepancy}), introduced more recently by Crossley in \cite{crossley2026categorical}. As the names suggest, strong crepancy implies fair crepancy, which implies weak crepancy. 

Another relevant notion is $\Perf(X)$-linearity, in the sense of Perry \cite{perry2019noncommutative}. Our resolution is $\Perf(X)$-linear; in fact, we show in \cite{GerpeShuklin} that every resolution obtained by the construction of Kuznetsov and Lunts is linear. This leads to our first theorem:

\begin{theorem}[Theorem \ref{cor: existence of resolution} and Theorem \ref{thm: weak crepancy}] For any snc variety $X$ with irreducible components $X_1,\dots,X_r$, there exists a weakly crepant $X$-linear categorical resolution $\cD$ with a semiorthogonal decomposition
\[\cD = \langle \Db(X_1),\dots,\Db(X_r) \rangle. \]
\end{theorem}

On the other hand, for rational singularities Bondal and Orlov (\cite[Section 5]{bondal2002derived}) conjectured that the functor $\pi_\ast$ should be a Verdier localization, that is, that the induced functor $\bar{\pi}_\ast\colon\Db(\widetilde{X})/\ker(\pi_\ast)\to\Db(X)$ should be an equivalence. The same question makes sense for any categorical resolution. In fact, categorical resolutions and Verdier localizations are closely related, as explored by Kuznetsov and Shinder in \cite[Section 5]{kuznetsov2025homologically}. In Section 4 we show that our functor $\pi_\ast$ is indeed a Verdier localization; to this end, we construct a $t$-structure on $\cD$ for which $\pi_\ast$ is $t$-exact.

\begin{theorem}[Theorem \ref{thm: t-structure} and Corollary \ref{corollary localization}] The functor $\pi_\ast\colon\cD\to\Db(X)$ is $t$-exact with respect to a glued $t$-structure on $\cD$ and the standard $t$-structure on $\Db(X)$. In particular, $\pi_*$ is a Verdier localization. 
\end{theorem}

The existence of such a $t$-structure suggests that one may obtain resolutions of NCCR type, in the sense of Van den Bergh \cite{van2004non}; we illustrate this in the last section for two  $\mathbb{P}^1$'s meeting at a node. Moreover, once we know that $\pi_\ast$ is a localization, we address the natural task of describing its kernel, which is needed for the subsequent discussion of fair crepancy in Section 6. In this regard, under the further assumption that $X$ has no triple intersections, we construct functors $\kappa_{ij}\colon\Db(X_i\cap X_j)\to \cD$ whose images generate the kernel. 

\begin{theorem}[Theorem \ref{kernel n components}] Let $X$ be an snc variety with no triple intersections, i.e.\ $X_i\cap X_j \cap X_k=\emptyset$ for pairwise distinct $i,j,k$. Then the kernel of the functor $\pi_\ast\colon\cD\to\Db(X)$ is generated by the image of 
    $$\bigoplus_{i< j}\kappa_{ij}\colon\bigoplus_{i< j}\Db(X_i\cap X_j)\to\cD.$$
\end{theorem}

Moreover, in Section 7 we show that the functors $\kappa_{ij}$ are spherical.

The last two theorems can be regarded as a noncommutative version of the Bondal--Orlov conjecture (\cite[Section 5]{bondal2002derived}, \cite[Conjecture 1.9]{efimov2020homotopy}).

Returning to crepancy, fair and strong crepancy require the resolution to be linear and, more precisely, to admit a relative Serre functor. In Section 6, we prove some general results on relative Serre functors of linear categories over a Gorenstein base, which we later use to discuss fair crepancy of the constructed resolutions. More precisely, we show:

\begin{theorem}[Theorem \ref{thm: relation of serre functors}]
    Let $\cD$ be a linear category over $\Perf(X)$ with $X$ proper and Gorenstein. Assume that $\cD$ admits an $X$-linear Serre functor. If $\cHom_{/X}(F,G)\in\Db(X)$ for all $F,G\in\cD$, then the relative Serre functor $S_{rel}$ exists and is given by
    \begin{equation}
        S_{rel}\simeq  S_\cD S_X^{-1}, 
    \end{equation}
    where $n\coloneqq\dim X$, $S_X^{-1}(-)\coloneqq (-\otimes \omega_X^\vee)[-n]$, and the tensor product denotes the action of $\Perf(X)$ on $\cD$. 
\end{theorem}

Furthermore, in our case we relate the relative Serre functor to the spherical functors (spherical objects for isolated singularities) associated with the kernel. This can also be seen as arising from a categorical flop: more precisely, for the case of two components, the relative Serre functor agrees with the flop-flop autoequivalence of a given flop. 
The relation between categorical flops, spherical functors, the kernel and the relative Serre functor was already established by Crossley \cite{crossley2026categorical} for the local model of an  snc variety in dimension $1$.

\subsection*{Acknowledgments} We thank Evgeny Shinder for suggesting this problem to us, many valuable discussions and his invaluable guidance. We also thank Alexey Elagin, Rina Anno, Timothy De Deyn and Calum Crossley for several helpful conversations on the topic. We declare that Claude has been used to detect typos, fix notation and check the correctness of statements and proofs. 

The authors were supported by the UKRI Horizon Europe guarantee award `Motivic invariants and birational geometry of simple normal crossing degenerations' EP/Z000955/1.

\subsection*{Notation and conventions}
All categories in this text are $k$-linear dg-categories or categories which admit a dg-enhancement. In this text, a $t$-structure on a pretriangulated dg-category $\mathcal A$ always means a $t$-structure on the underlying homotopy category.   If $\fD$ is a dg-category and $F,G$ are objects of $\fD$, we denote by $\Hom_\fD(F,G)$ the hom-complex. All functors are derived. 

Throughout this paper, adjunctions between dg-functors
$\mathcal A \underset{G}{\overset{F}{\rightleftarrows}} \mathcal B$
are understood as adjunctions between the corresponding quasi-functors
in the sense of \cite[\S7.1]{Genovese}. That is, the adjunction
is given by a chosen quasi-isomorphism of
$\mathcal B$--$\mathcal A$-bimodules
\[
  \operatorname{Hom}_{\mathcal B}(F(a),b)
  \simeq
  \operatorname{Hom}_{\mathcal A}(a,G(b))
\]
natural in $a\in \mathcal A$ and $b \in \mathcal B$.

\section{Preliminaries}

In this section, we collect some results on dg-categories and algebraic geometry that we will use later.

\subsection{Derived tensor product of bimodules}

Let $k$ be a field. For a small $k$-linear dg-category $\mathcal A$,
we write $\mathbf D(\mathcal A)$ for the derived dg-category of right
$\mathcal A$-modules and $h_a=\operatorname{Hom}_{\mathcal A}(-,a)$
for the module represented by $a\in\mathcal A$.
By an $\mathcal A$--$\mathcal B$-bimodule we mean an object of
$\mathbf D(\mathcal A^{\mathrm{op}}\otimes_k\mathcal B)$.

Let $M$ be a right $\mathcal A$-module and $N$ a left $\mathcal A$-module.
Their tensor product over $\mathcal A$ is the complex
\[
  M\otimes_{\mathcal A}N
  =
  \operatorname{coker}\!\left(
    \bigoplus_{a,b\in\mathcal A}
    M(b)\otimes_k\mathcal A(a,b)\otimes_k N(a)
    \xrightarrow{\ \nu\ }
    \bigoplus_{a\in\mathcal A}M(a)\otimes_k N(a)
  \right),
\]
where $\nu(m\otimes f\otimes x)=mf\otimes x-m\otimes fx$
(see \cite[\S6.1]{Keller}).

To compute the derived tensor product, we use the bar resolution of the
diagonal $\mathcal A$--$\mathcal A$-bimodule
\cite[Example~6.6]{Keller}. Following the notation of
\cite[formula~(8.1)]{PolishchukVaintrob}, we write
$\operatorname{Bar}_n(\mathcal A)$ for the term in degree $-n$.
For $n\geq 0$ it is given by
\[
  \operatorname{Bar}_n(\mathcal A)(a,b)
  =
  \bigoplus_{a_0,\ldots,a_n\in\mathcal A}
  \mathcal A(a_0,a)\otimes_k
  \mathcal A(a_1,a_0)\otimes_k\cdots\otimes_k
  \mathcal A(a_n,a_{n-1})\otimes_k
  \mathcal A(b,a_n).
\]
For each pair $(a,b)$ this gives a bicomplex. The vertical differential
is the internal differential on the tensor product of complexes.
The horizontal differential is the alternating sum of the bar face maps,
given for $n\geq 1$ by
\[
  d(f_0\otimes\cdots\otimes f_{n+1})
  =
  \sum_{i=0}^{n}(-1)^i
  f_0\otimes\cdots\otimes(f_i f_{i+1})\otimes\cdots\otimes f_{n+1}.
\]
Let $\operatorname{Bar}(\mathcal A)
=\operatorname{Tot}^{\oplus}(\operatorname{Bar}_{\bullet}(\mathcal A))$
be the resulting total dg-bimodule. The derived tensor product of $M$
and $N$ is given by
\[
  M\otimes_{\mathcal A}^{\mathbf L}N
  \simeq
  M\otimes_{\mathcal A}\operatorname{Bar}(\mathcal A)
   \otimes_{\mathcal A}N
\]
(see \cite[\S5, formula~(5.1)]{efimov2020homotopy}).

Now suppose that $M$ is an $\mathcal A$--$\mathcal B$-bimodule and
$N$ is a $\mathcal B$--$\mathcal C$-bimodule.
Their derived tensor product is the $\mathcal A$--$\mathcal C$-bimodule
whose value at $(X,Y)$ is the complex
\[
  (M\otimes_{\mathcal B}^{\mathbf L}N)(X,Y)
  =
  M(X,-)\otimes_{\mathcal B}^{\mathbf L}N(-,Y)
\]
for $X\in\mathcal A$ and $Y\in\mathcal C$.

\subsection{Bimodules and cocontinuous functors}

Let $\mathcal A$ and $\mathcal B$ be small $k$-linear dg-categories. Then $\mathcal A$--$\mathcal B$-bimodules correspond naturally to
cocontinuous functors from $\mathbf D(\mathcal A)$ to $\mathbf D(\mathcal B)$. More precisely, by \cite[Corollary~7.6]{Toen}, we have an equivalence
\begin{equation}\label{derived_exp_law}
  \mathbf D(\mathcal A^{\mathrm{op}}\otimes_k\mathcal B)
  \simeq
  \operatorname{Fun}_L\bigl(\mathbf D(\mathcal A),\mathbf D(\mathcal B)\bigr),
\end{equation}
where $\operatorname{Fun}_L$ denotes the dg-category of cocontinuous $k$-linear quasi-functors.

Under \eqref{derived_exp_law}, a bimodule $\varphi$ corresponds to the functor
\[
  \mathbf L\operatorname{Ind}_{\varphi}\colon
  \mathbf D(\mathcal A)\longrightarrow\mathbf D(\mathcal B)
\]
given by the formula
\[
  \bigl(\mathbf L\operatorname{Ind}_{\varphi}(M)\bigr)(b)
  \simeq M\otimes_{\mathcal A}^{\mathbf L}\varphi(-,b).
\]
This functor is the derived left Kan extension of $a\mapsto\varphi(a,-)$ along the Yoneda embedding $\mathcal A\hookrightarrow\mathbf D(\mathcal A)$.
Conversely, the bimodule corresponding to a cocontinuous quasi-functor
$T\colon\mathbf D(\mathcal A)\to\mathbf D(\mathcal B)$ is given by
\[
  \varphi_T(a,b)=T(h_a)(b).
\]
In particular, the diagonal bimodule $I_{\mathcal A}(a,a')=\operatorname{Hom}_{\mathcal A}(a',a)$ corresponds to the identity functor on $\mathbf D(\mathcal A)$.

A dg-functor $F\colon\mathcal A\to\mathcal B$ determines an $\mathcal A$--$\mathcal B$-bimodule $\varphi_F$ and a $\mathcal B$--$\mathcal A$-bimodule $\varphi_{F^{\mathrm{op}}}$ given by
\[
  \varphi_F(a,b)=\operatorname{Hom}_{\mathcal B}(b,F(a)),
  \qquad
  \varphi_{F^{\mathrm{op}}}(b,a)=\operatorname{Hom}_{\mathcal B}(F(a),b).
\]
The functor associated with $\varphi_F$ is
\[
  \mathbf L\operatorname{Ind}_{\varphi_F}\colon
  \mathbf D(\mathcal A)\longrightarrow\mathbf D(\mathcal B)
\]
and is given by the formula
\begin{equation}\label{upper_star}
  \bigl(\mathbf L\operatorname{Ind}_{\varphi_F}(M)\bigr)(b)
  \simeq M\otimes_{\mathcal A}^{\mathbf L}
         \operatorname{Hom}_{\mathcal B}(b,F(-)).
\end{equation}


\subsection{Gluing of dg-categories}

Our construction is based on that of \cite{kuznetsov2015categorical}, which relies on the gluing of dg-categories. We refer to \cite{kuznetsov2015categorical} and \cite{efimov2020homotopy} for a study of these gluings and their properties. We collect here, without proofs, the main definitions and properties needed in this work.

\begin{definition}
    Let $\fD_1$ and $\fD_2$ be two small dg-categories. Consider a bimodule $\varphi\in(\fD_2^{op}\otimes\fD_1)$-dgm. We define the gluing $\fD\coloneqq\fD_1\times_\varphi\fD_2$ as follows:
    \begin{itemize}
        \item the \textit{objects} are triples $F=(F_1,F_2,\mu_F)$ where $F_i\in\fD_i$ and $\mu_F\in\varphi(F_2,F_1)$ is a closed element of degree $0$.
        \item the \textit{complexes of morphisms} are defined so that they fit into the distinguished triangle of complexes of vector spaces
        \begin{equation}
        \label{eq:hom of gluing}
        \Hom_{\fD}(F,G)\rightarrow \Hom_{\fD_1}(F_1,G_1)\oplus \Hom_{\fD_2}(F_2,G_2)\xrightarrow{(\mu_G, -\mu_F) }\varphi(G_2,F_1)   
        \end{equation}
        where $(\mu_G, -\mu_F) (h_1,h_2)=\mu_G\circ  h_1 - h_2\circ \mu_F$. 
    \end{itemize}
\end{definition}

This construction comes with the following natural dg-functors:
\begin{align*}
    I_1\colon \fD_1\to \fD, \hspace{1.5cm} F_1\mapsto (F_1,0,0)\\
    I_2\colon \fD_2\to \fD, \hspace{1.5cm} F_2\mapsto (0,F_2,0)
\end{align*}

which admit the following adjoints:
\begin{align}\label{functors recollement}
 &I_1^\ast\colon\fD\to\fD_1, \hspace{1.5cm}& (F_1,F_2,\mu_F)\mapsto F_1\\
  &  I_2^!\colon\fD\to\fD_2, \hspace{1.5cm}& (F_1,F_2,\mu_F)\mapsto F_2\\
   & I_1^!\colon\fD\to\fD_1\text{-dgm}, \hspace{1.5cm}& (F_1,F_2,\mu_F)\mapsto \Cone(\mu_F)[-1].
\end{align}
If $\fD_1$ and $\fD_2$ are pretriangulated, the glued category $\fD$ is pretriangulated as well. Moreover, the existence of the previous adjoints induces natural semiorthogonal decompositions on the 
categories $\fD$ and $\bD(\fD)$. More precisely, one has:
\begin{align}
    \fD=\langle\fD_1,\fD_2\rangle \hspace{2cm} \bD(\fD)=\langle\bD(\fD_1),\bD(\fD_2)\rangle.
\end{align}
 For details, see 
 \cite[Section 4]{kuznetsov2015categorical}.



We will use the following gluing construction throughout the paper.

\begin{example}\label{KL_example}
Let
\[
  \mathcal A\xrightarrow{F_1}\mathcal C\xleftarrow{F_2}\mathcal B
\]
be a diagram of dg-categories. We define an
$\mathcal A$--$\mathcal B$-bimodule $\BimK$ by the formula
\[
  \BimK(a,b)=\operatorname{Hom}_{\mathcal C}(F_2(b),F_1(a)).
\]
Under \eqref{derived_exp_law}, the functor associated with $\BimK$ is
\[
  F_{2\ast}F_1^{\ast}\colon
  \mathbf D(\mathcal A)\longrightarrow\mathbf D(\mathcal B),
\]
where $F_1^{\ast}$ denotes derived induction along $F_1$ and
$F_{2\ast}$ denotes restriction along $F_2$. Indeed, for
$a\in\mathcal A$ and $b\in\mathcal B$ we have
\[
  (F_{2\ast}F_1^{\ast}h_a)(b) = (F_1^{\ast}h_a)(F_2(b)) \simeq h_{F_1(a)}(F_2(b)) = \operatorname{Hom}_{\mathcal C}(F_2(b),F_1(a)) = \BimK(a,b).
\]

Suppose now that the diagram above is part of a square of dg-categories
\begin{equation}
\begin{tikzcd}
  \mathcal A \arrow[r, "F_1"] & \mathcal C \\
  \mathcal C_0 \arrow[u, "P_1"] \arrow[r, "P_2"']
    & \mathcal B \arrow[u, "F_2"']
\end{tikzcd}
\end{equation}
which commutes up to a given dg-natural equivalence
$\eta\colon F_2P_2\xrightarrow{\sim}F_1P_1$. The following lemma can be checked in the same way as the corresponding statement in \cite[Section~6.2]{kuznetsov2015categorical}.

\begin{lemma}
\label{pullback functor}
There exists a dg-functor
\[
  \pi^\ast\colon\mathcal C_0\longrightarrow
  \mathcal B\times_{\BimK}\mathcal A
\]
acting on objects by
\[
  \pi^\ast(c)=(P_2(c),P_1(c),\eta_c),
\]
where $\eta_c\colon F_2P_2(c)\to F_1P_1(c)$ is a canonical quasi-isomorphism. 
\end{lemma}

\end{example}

\subsection{Adjoint bimodules}

\begin{definition}[Adjoint bimodules]
Let $\mathcal A$ and $\mathcal B$ be dg-categories. Suppose that $M$ is
an $\mathcal A$--$\mathcal B$-bimodule and $N$ is a
$\mathcal B$--$\mathcal A$-bimodule. We say that $N$ is right adjoint
to $M$ if the corresponding functor
\[
  \mathbf L\operatorname{Ind}_N\colon
  \mathbf D(\mathcal B)\longrightarrow\mathbf D(\mathcal A)
\]
is right adjoint to $\mathbf L\operatorname{Ind}_M$.\footnote{In
particular, this gives an adjunction on the homotopy categories.}
\end{definition}

\begin{remark}
One can define adjoint bimodules without using the equivalence
\eqref{derived_exp_law} by writing the triangle identities for the
unit and counit in terms of bimodules (see \cite[\S5, p.~19]{efimov2020homotopy}).
\end{remark}

\begin{example}\label{example: bim E}
Now suppose that $F_1$ and $F_2$ admit right adjoints $G_1$ and $G_2$,
respectively, so that we have a diagram
\[
  \mathcal A\xleftarrow{G_1}\mathcal C\xrightarrow{G_2}\mathcal B.
\]
Following \cite[Definition~5.5]{efimov2020homotopy}, we define the
$\mathcal B$--$\mathcal A$-bimodule $\BimE$ by the formula
\[
  \BimE(b,a)=\operatorname{Hom}_{\mathcal B}(G_2(-),b)\otimes_{\mathcal C}^{\mathbf L}\operatorname{Hom}_{\mathcal A}(a,G_1(-)).
\]

Under \eqref{derived_exp_law}, the functor associated with $\BimE$ is
\[
  G_1^{\ast}G_{2\ast}\colon
  \mathbf D(\mathcal B)\longrightarrow\mathbf D(\mathcal A).
\]
Indeed, let $\psi$ be the bimodule associated with
$G_1^{\ast}G_{2\ast}$ via \eqref{derived_exp_law}. Then
\[
  \psi(b,a)=(G_1^{\ast}G_{2\ast}h_b)(a).
\]
By \eqref{upper_star}, we have
\[
  (G_1^{\ast}G_{2\ast}h_b)(a) \simeq G_{2\ast}(h_b)\otimes_{\mathcal C}^{\mathbf L}\operatorname{Hom}_{\mathcal A}(a,G_1(-)) = \operatorname{Hom}_{\mathcal B}(G_2(-),b)\otimes_{\mathcal C}^{\mathbf L}\operatorname{Hom}_{\mathcal A}(a,G_1(-)) = \BimE(b,a).
\]
Thus $\psi\simeq\BimE$.
\end{example}

\begin{corollary}\label{bimod_adjunc}
The bimodule $\BimE$ is right adjoint to the bimodule $\BimK$.
\end{corollary}

\begin{proof}
For $i=1,2$, the adjunction $F_i\dashv G_i$ gives
\[
  \operatorname{Hom}_{\mathcal C}(F_i(-),-)
  \simeq
  \operatorname{Hom}(-,G_i(-))
\]
as bimodules, where the Hom on the right is taken in $\mathcal A$ for
$i=1$ and in $\mathcal B$ for $i=2$. Thus restriction along $F_i$
and derived induction along $G_i$ are given by the same bimodule,
so $F_{i\ast}\simeq G_i^{\ast}$. For $a\in\mathbf D(\mathcal A)$ and
$b\in\mathbf D(\mathcal B)$ we therefore have natural quasi-isomorphisms
\[
  \operatorname{Hom}_{\mathbf D(\mathcal A)}(a,G_1^{\ast}G_{2\ast}b)
  \simeq \operatorname{Hom}_{\mathbf D(\mathcal C)}(F_1^{\ast}a,G_{2\ast}b)
  \simeq \operatorname{Hom}_{\mathbf D(\mathcal B)}(G_2^{\ast}F_1^{\ast}a,b)
  \simeq \operatorname{Hom}_{\mathbf D(\mathcal B)}(F_{2\ast}F_1^{\ast}a,b).
\]
Hence $G_1^{\ast}G_{2\ast}$ is right adjoint to $F_{2\ast}F_1^{\ast}$.
\end{proof}

\begin{example}
Let $X$, $T$ and $S$ be smooth schemes over $k$ in a Cartesian diagram
\begin{equation}\label{main_ex}
  \begin{tikzcd}
    X \arrow[d, "f"'] & T \arrow[l, "j"'] \arrow[d, "p"] \\
    Y                 & S \arrow[l, "i"']
  \end{tikzcd}
\end{equation}
where $f$ is proper and $i$ is a closed immersion. Consider the two diagrams
\[
  \operatorname{Perf}(X)\xrightarrow{j^{\ast}}
  \operatorname{Perf}(T)\xleftarrow{p^{\ast}}\operatorname{Perf}(S)
  \qquad\qquad
  \mathbf D^{\mathrm b}(X)\xleftarrow{j_{\ast}}
  \mathbf D^{\mathrm b}(T)\xrightarrow{p_{\ast}}\mathbf D^{\mathrm b}(S).
\]
Since $X$, $T$ and $S$ are smooth, the functors in the left-hand diagram
are left adjoint to the corresponding functors in the right-hand diagram.
The functors associated with $\BimK$ and $\BimE$ via
\eqref{derived_exp_law} are, respectively,
\[
  p_{\ast}j^{\ast}\colon
  \mathbf D(X)\longrightarrow
  \mathbf D(S)
  \qquad\qquad
  j_{\ast}p^{!}\colon
  \mathbf D(S)\longrightarrow
  \mathbf D(X),
\]
and the functor on the right is right adjoint to the functor on the left.
\end{example}


\begin{definition}[{\cite{efimov2020homotopy}}]
An $\mathcal A$--$\mathcal B$-bimodule $\varphi$ is \textit{perfect over $\mathcal B$} if, for every $a\in\mathcal A$, the right $\mathcal B$-module $\varphi(a,-)$ belongs to $\operatorname{Perf}(\mathcal B)$.
\end{definition}

\begin{remark}\label{rem:perfect-over-B}
Note that $\varphi$ is perfect over $\mathcal B$ if and only if
\[
  \mathbf L\operatorname{Ind}_{\varphi}\colon
  \mathbf D(\mathcal A)\longrightarrow\mathbf D(\mathcal B)
\]
preserves compact objects. Indeed, $\mathbf L\operatorname{Ind}_{\varphi}(h_a)\simeq\varphi(a,-)$, and the compact objects of $\mathbf D(\mathcal A)$ form the thick
subcategory generated by the representable modules $h_a$. So it suffices to check that each $\varphi(a,-)$ is compact in
$\mathbf D(\mathcal B)$, which is precisely the condition above.
\end{remark}

From now on, we assume that $\mathcal A$ and $\mathcal B$ are pretriangulated. Let us now construct an explicit equivalence between $\mathcal A\times_{\BimE}\mathcal B$ and $\mathcal B\times_{\BimK}\mathcal A$. Applying the extension procedure of \cite[Remark~4.3]{efimov2020homotopy} to the functor constructed in the proof of \cite[Lemma~5.1]{efimov2020homotopy}, we obtain a functor
\[
  \operatorname{pr}\colon
  \mathcal A\times_{\BimE}\mathcal B
  \longrightarrow
  \mathcal B\times_{\BimK}\mathcal A.
\]
In the above notation, an object of $\mathcal A\times_{\BimE}\mathcal B$ is a triple $(a,b,\eta)$ with $\eta\in Z^0\BimE(b,a)$. Writing $\eta$ also for the corresponding map $G_2F_1a\to b$, we define
\[
  \operatorname{pr}(a,b,\eta)
  =(\operatorname{Cone}(\eta),a[1],\tau),
\]
where $\tau$ is the canonical map
\[
  \operatorname{Cone}(G_2F_1a\xrightarrow{\eta}b)
  \longrightarrow G_2F_1(a[1]).
\]

\begin{proposition}
\label{pr_is_an_eq}The functor
\[
  \operatorname{pr}\colon
  \mathcal A\times_{\BimE}\mathcal B
  \longrightarrow
  \mathcal B\times_{\BimK}\mathcal A
\]
is a quasi-equivalence.
\end{proposition}

\begin{proof}
By construction, we have the following commutative diagram
\[
\begin{tikzcd}[column sep=large, row sep=large]
  \mathcal A\times_{\BimE}\mathcal B
    \arrow[r, "\operatorname{pr}"]
    \arrow[d, hook, "\operatorname{Yoneda}"']
  & \mathcal B\times_{\BimK}\mathcal A
    \arrow[d, hook, "\operatorname{Yoneda}"] \\
  \mathbf D(\mathcal A\times_{\BimE}\mathcal B)
    \arrow[r, "\mathbf L\operatorname{Ind}_{\operatorname{pr}}"']
  & \mathbf D(\mathcal B\times_{\BimK}\mathcal A).
\end{tikzcd}
\]
We may apply \cite[Lemma~5.1]{efimov2020homotopy}, since $\BimK$ is perfect over $\mathcal B$ by Remark~\ref{rem:perfect-over-B}. Combining this with \cite[Proposition~4.2(1) and Lemma~5.1]{efimov2020homotopy}, we conclude that $\operatorname{pr}$ is a Morita equivalence. Thus, the bottom arrow is an equivalence. Since the vertical arrows are Yoneda embeddings, it follows that $\operatorname{pr}$ is quasi-fully
faithful. It remains to show that $\operatorname{pr}$ is essentially surjective on the level of homotopy categories.

Suppose we are given an object $(\beta,\alpha,\gamma)\in\mathcal B\times_{\BimK}\mathcal A$, where $\gamma\colon\beta\to G_2F_1\alpha$. Let $\eta$ be the first map in the distinguished triangle
\[
  (G_2F_1\alpha)[-1]\xrightarrow{\eta}
  \operatorname{fib}(\gamma)\longrightarrow
  \beta\xrightarrow{\gamma}G_2F_1\alpha.
\]
Consider the object $(\alpha[-1],\operatorname{fib}(\gamma),\eta)$ of $\mathcal A\times_{\BimE}\mathcal B$. By definition, $\operatorname{pr}$ sends it to $(\operatorname{Cone}(\eta),\alpha,\tau)$, where $\tau\colon\operatorname{Cone}(\eta)\to G_2F_1\alpha$ is the canonical map. The triangle above identifies $\operatorname{Cone}(\eta)$ with $\beta$ and $\tau$ with $\gamma$. Thus
\[
  \operatorname{pr}(\alpha[-1],\operatorname{fib}(\gamma),\eta)
  \simeq (\beta,\alpha,\gamma)
\]
in the homotopy category of $\mathcal B\times_{\BimK}\mathcal A$, as required.
\end{proof}

\subsection{Categorical resolutions}
Since we work with dg-enhanced categories, we need the following definition:

\begin{definition}
    A  partial dg-resolution of a proper variety $X$ is a  dg-functor  $\pi^\ast\colon \dgPerf(X) \to \fD$ to a small pretriangulated dg-category $\fD$ which induces a fully faithful functor on homotopy categories. If $\fD$ is smooth and proper, we say that $\pi^\ast$ is a dg-resolution.
\end{definition}
This definition is related to Definition \ref{def: categorical resolution} as follows:
\begin{proposition}[{\cite[Proposition 3.13]{kuznetsov2015categorical}}]
\label{prop: dg to cat res}
    Every dg-resolution $\pi^\ast\colon\dgPerf(X)\to\fD$ gives rise to a categorical resolution.
\end{proposition}

\begin{proof}
    The fully faithful functor $\pi^\ast\colon \dgPerf(X)\to\fD$ can be extended to $\pi^\ast\coloneqq\bL\operatorname{Ind}_{\pi^\ast}\colon\bD(\dgPerf(X))\to\bD(\fD)$, which admits a right adjoint $\pi_\ast\coloneqq\operatorname{Res}_{\pi^\ast}\colon \bD(\fD)\to\bD(\dgPerf(X))$, both of which commute with arbitrary coproducts. Since $\pi^\ast$ preserves compact objects, one gets a fully faithful embedding $\pi^\ast\colon\Perf(X)\to\cD$, where $\cD\coloneqq[\fD]=\bD(\fD)^c$. The reason why $\pi_\ast(\cD)$ lies in $\Db(X)$ is discussed in \cite[Remark 3.14]{kuznetsov2015categorical}.
\end{proof}

Crepancy is a central notion in the study of categorical resolutions, and several versions of it exist. Strong and weak crepancy were introduced in \cite{kuznetsov2008lefschetz}, while fair crepancy was introduced more recently by Crossley \cite{crossley2026categorical}.

\begin{definition}\label{def: weak crepancy}
    We say that a categorical resolution $(\cD,\pi^\ast,\pi_\ast)$ is weakly crepant if $\pi^\ast$ is also right adjoint to $\pi_\ast$.
\end{definition}

If the category is linear over $\Perf(X)$ and admits a relative Serre functor, two further notions are available:

\begin{definition}\label{def: fair crepancy}
    We say that a categorical resolution is fairly crepant if the relative Serre functor restricts to $\ker(\pi_\ast)$ as a shift, that is,
    \begin{equation*}
      S_{rel}|_{\ker(\pi_\ast)}\simeq[d]
        \end{equation*}
   for some integer $d$, which is called the index of crepancy.
\end{definition}

\begin{definition}\label{def: strong crepancy}
    A categorical resolution is strongly crepant if the relative Serre functor is isomorphic to the identity functor.
\end{definition}

\subsection{Derived inverse image functors for bounded categories} 

Let $i:Z\hookrightarrow X$ be a closed immersion with ideal sheaf $\mathcal I$. Recall that $i$ is called \textit{regular} if every point $x$ of $Z$ has an open neighborhood $U\subset X$ such that the ideal $\mathcal I(U)$ is generated by a regular sequence $f_1,\dots,f_n\in \cO_X(U)$. Consider the functors 
$$i_*:\Db(Z)\to  \Db(X);\,\,\, i^*: \bD(X)\to \bD(Z).$$

\begin{lemma}\label{exitence_of_i^*}
Suppose $i:Z\to X$  is a regular closed immersion. Then the functor $i^*$  maps bounded complexes with coherent cohomology to bounded complexes with coherent cohomology. In particular, $i_*$ admits a left adjoint 
$$i^*: \Db(X)\to \Db(Z).$$
\end{lemma}
\begin{proof}
It suffices to check that $i$ has finite Tor-dimension
(see \cite[p.~2]{kuznetsov2010derived}), that is, that there exists
$d\geq 0$ such that $\operatorname{Tor}^{\cO_X}_p(i_*\cO_Z,\mathcal F)=0$ for every $\cO_X$-module $\mathcal F$ and every $p>d$. This can be checked using local Koszul resolutions (see \cite[Lemma 37.61.7, Tag 068C]{stacks-project} for details). 
\end{proof}

\section{Construction of the resolution}

In this section we construct a weakly crepant categorical resolution of a proper simple normal crossing variety $X=\bigcup_{i=1}^r X_i$. We follow the construction of Kuznetsov and Lunts in 
\cite{kuznetsov2015categorical}. More concretely, we have in mind the following sequence of blow-ups:
\begin{figure}[H]
\begin{tikzcd}
{X_r} \arrow[r] & {\bigcup_{i=r-1}^rX_i} \arrow[r] & {\dots} \arrow[r] & {\bigcup_{i=3}^rX_i} \arrow[r] & {\bigcup_{i=2}^rX_i} \arrow[r] & {X.} \\
             & {X_{r-1}} \arrow[u,hook] &              & {X_3} \arrow[u,hook] & {X_2} \arrow[u,hook] &  {X_1} \arrow[u,hook] 
\end{tikzcd}
\end{figure}

 
The only difference with the picture from \cite{kuznetsov2015categorical} is that the horizontal morphisms are not birational. Set $X'\coloneqq\bigcup_{i=2}^rX_i$ and $Z'\coloneqq X'\cap X_1$.  One should observe that blowing up a component of an snc variety results in the contraction of it. Hence, we have a diagram:
\begin{equation}
\begin{tikzcd}\label{diag: X1-X2 diagram}
{Z'} \arrow[r, "j'"] \arrow[d, "j_1"] & {X'} \arrow[d,"i'"] \\
{X_1} \arrow[r, "i_1"]           & {X}          
\end{tikzcd}
\end{equation}
and let us  set $t\coloneqq i' j'\simeq i_1j_1$.

\begin{lemma}\label{lem: partial dg}
    In this setting, the functor $\pi^\ast_1\colon\dgPerf(X)\to\dgPerf(X_1)\times_{\varphi'}\dgPerf(X')$ introduced in Lemma \ref{pullback functor} is a partial dg-resolution. 
\end{lemma}

\begin{proof}
    Applying the snake lemma to the diagram
\begin{equation*}   
\begin{tikzcd}
{0} \arrow[r] & {i'_{\ast}\cO_{X'}(-Z')} \arrow[r] \arrow[d] & {i'_{\ast}\cO_{X'}} \arrow[r] \arrow[d] & {t_\ast\cO_{Z'}} \arrow[r] \arrow[d] & {0} \\
{0} \arrow[r] & {\cO_X} \arrow[r]           & {i_{1\ast}\cO_{X_1}\oplus i'_{\ast}\cO_{X'}} \arrow[r]           & {t_\ast\cO_{Z'}} \arrow[r]           & {0}
\end{tikzcd}
\end{equation*}
we obtain the triangle
\begin{equation}
        \label{eq: mayer--vietoris}
        i'_{\ast}\cO_{X'}(-Z')\to\cO_X\to i_{1\ast}\cO_{X_1}.
    \end{equation}
Hence the ideal sheaf $\mathcal{I}_{X_1}$ of $X_1$ in $X$ satisfies $\mathcal{I}_{X_1}\simeq i'_{\ast} \cO_{X'}(-Z')$, since both fit into a triangle with the restriction morphism $\cO_X\rightarrow i_{1\ast}\cO_{X_1}$. In the terminology of \cite{kuznetsov2015categorical}, $X_1$ is a non-rational center for $i'$.
 Therefore, $\pi^\ast_1$ is fully faithful by \cite[Proposition 6.5]{kuznetsov2015categorical}.
\end{proof}

To construct a dg-resolution of $X=\cup_{i=1}^r X_i$, we iterate this construction. But first we need the following lemma. Note that we have a functor 
$$j'_*:\Db(Z')\to  \Db(X').$$

\begin{lemma}\label{j'*_preserve_boundedness}
    The functor $j'_*$ admits a left adjoint 
$$j'^*: \Db(X')\to \Db(Z').$$
\end{lemma}

\begin{proof}
    By Lemma \ref{exitence_of_i^*}, it suffices to check that $j'$ is regular. Since $X'$ is the blow-up of $X$ along $X_1$, $Z'$ is the exceptional divisor and hence an effective Cartier divisor on $X'$. By \cite[Lemma~31.14.2, Tag~01WS]{stacks-project}, $Z'$ is locally cut out by a single nonzerodivisor, so $j'$ is a regular closed immersion.
\end{proof}

\begin{theorem}
\label{cor: existence of resolution}
   Let $X=\cup_{i=1}^r X_i$ be a proper simple normal crossing variety. Then there exists a categorical resolution $\cD$ admitting a semiorthogonal decomposition $\cD=\langle\Db(X_1),\dots,\Db(X_r)\rangle$. 
   Moreover, it is $X$-linear and the action  preserves  the semiorthogonal decomposition.    
\end{theorem}

\begin{proof}
We argue by induction on the number of components. Consider the blow-up diagram \eqref{diag: X1-X2 diagram}.
 By the induction hypothesis, $X'$ admits a dg-resolution $\pi'^\ast\colon\dgPerf(X')\to\cD'$, and we define $\cD\coloneqq \dgPerf(X_1)\times_\varphi\cD'$, where $\varphi$ is the bimodule induced by the functor $ j_{1\ast}j'^\ast \pi'_\ast\colon  \mathbf{ D}(\cD')\to \mathbf{ D}(X_1)$. 
Note that $j'^\ast$ preserves bounded complexes by Lemma \ref{j'*_preserve_boundedness}. 
Hence $\bL\varphi(\cD')\subset \Db(X_1)$, so $\bL\varphi$ preserves compact objects, 
and $\cD$ is smooth and proper by \cite[Proposition 3.6, Proposition 4.9]{kuznetsov2015categorical}.

We define the dg-functor $\dgPerf(X)\xrightarrow{\pi_1^\ast}\dgPerf(X_1)\times_{\varphi'}\dgPerf(X')\xrightarrow{\pi_2^\ast}\cD$ where $\varphi'$ is constructed from diagram \eqref{diag: X1-X2 diagram} as in Example \ref{KL_example}, and $\pi_1^\ast$ is the functor constructed in Lemma \ref{pullback functor}. Moreover, there are natural quasi-isomorphisms of $(\dgPerf(X')^{op}\otimes\dgPerf(X_1))$-dg-modules
$$c:\varphi'(-,-)\simeq  \Hom_{\Db(X_1)}(-,j_{1\ast}j'^\ast -)\simeq \Hom_{\Db(X_1)}(-,j_{1\ast}j'^\ast \pi'_\ast \pi'^\ast -)\simeq \varphi(\pi'^\ast (-),-).$$
Hence, by \cite[Proposition 4.11]{kuznetsov2015categorical}, we get a dg-functor $\pi_2^\ast$ defined by
\begin{equation}    \pi_2^\ast(F_1,F_{X'},\mu'_F)\coloneqq ( F_1,\pi'^\ast F_{X'},c(\mu'_F)).
\end{equation}
In addition, since $\pi'^\ast$ is a dg-resolution, \cite[Proposition 4.11]{kuznetsov2015categorical} also implies that $\pi^\ast_2$ is quasi-fully faithful, and hence $\pi^\ast\coloneqq\pi_2^\ast\circ\pi_1^\ast$ is a dg-resolution. Since $\cD'=\langle\Db(X_2),\dots,\Db(X_r)\rangle$ by the induction hypothesis, we obtain that $\cD=\langle\Db(X_1),\dots,\Db(X_r)\rangle$.

The linearity statement follows from a more general result in our work in progress \cite{GerpeShuklin}, where we show that the construction of \cite{kuznetsov2015categorical} is linear over the base scheme. In Proposition \ref{isomorphic bimodules} we show that our construction coincides with that of Kuznetsov and Lunts \cite{kuznetsov2015categorical}.
\end{proof}

\begin{remark}\label{rem: linear structure}
In \cite{GerpeShuklin} we describe the $X$-linear structure on $\cD$. With respect to this structure, both $\pi^\ast$ and $\pi_\ast$ are $X$-linear. In particular, $\pi_\ast(F\otimes P)\simeq\pi_\ast F\otimes P$.

The induced action
\begin{equation}
    -\otimes -\colon \cD\times\Perf(X)\to\cD
\end{equation}
is described inductively by
\begin{equation}
    (F_1,F',\mu_F)\otimes P
    \simeq (F_1\otimes i_1^\ast P,F'\otimes i'^\ast P,\bar{\mu}_F),
\end{equation}
where the tensor product in the first component is the usual one and in the second component it denotes the action of $\Perf(X')$ on $\cD'$.

By the $X'$-linearity of $\pi'_\ast$, we have $\pi'_\ast(F'\otimes i'^\ast P)\simeq\pi'_\ast F'\otimes i'^\ast P$. Under this identification and adjunction, $\bar{\mu}_F$ corresponds to $\mu_F\otimes 1_{t^\ast P}$, where we view $\mu_F$ as a map
$j_1^\ast F_1\to {j'}^\ast\pi'_\ast F'$ and $t=i_1j_1=i'j'$.
\end{remark}

\begin{proposition}\label{isomorphic bimodules}
   The bimodule associated with the diagram
   \[
\begin{tikzcd}
\mathcal D' \arrow[r, "\pi'_*"] & \Db(X') \arrow[r, "j^{'*}"] & \Db(Z')                          \\
                               &                          & \Perf(X_1) \arrow[u, "j_1^*\iota"]
\end{tikzcd}\]
    is quasi-isomorphic to the regluing bimodule $\tilde{\varphi}$ of \cite{kuznetsov2015categorical}.

\end{proposition}

\begin{proof}
    By \cite[Proposition~4.13(a)]{kuznetsov2015categorical}, the regluing bimodule of the Kuznetsov--Lunts construction corresponds to the functor 
    $$\mathbf D(\fD')\overset{\pi'_*}{\longrightarrow}\mathbf D( X')\overset{j^{'*}}{\longrightarrow}\mathbf D( Z')\overset{j_{1*}}{\longrightarrow}\mathbf D( X_1).$$
    Hence, 
    \[\tilde \varphi(-,-)=\operatorname{Hom}_{\mathbf D(X_1)}(-,j_{1*}j'^*\pi'_*(-))\iso \operatorname{Hom}_{\mathbf D(Z')}(j_1^*(-),j'^*\pi'_*(-))\]
    and 
    \[\operatorname{Hom}_{\mathbf D(Z')}(j_1^*(-),j'^*\pi'_*(-))\iso\operatorname{Hom}_{\Db(Z')}(j_1^*\iota(-),j'^*\pi'_*(-))\]
    by Lemma \ref{j'*_preserve_boundedness}. 
\end{proof}

\begin{remark}
\label{remartk: order of components}
    Note that the construction of the resolution depends on the choice of an ordering of the components. In Section~\ref{subsec: categorical flop} we construct, in the case of two components, an equivalence between the two possible resolutions via a flop.
\end{remark}

In the rest of this section, we show the weak crepancy of the categorical resolution constructed in Theorem \ref{cor: existence of resolution}. 

\begin{theorem}
\label{thm: weak crepancy}
    Let $X=\cup_{i=1}^r X_i$ be a simple normal crossing variety. Then the categorical resolution constructed in Theorem \ref{cor: existence of resolution} is weakly crepant.
\end{theorem}

We first prove some lemmas needed for the proof of the theorem. Note that, in the notation of Theorem \ref{cor: existence of resolution}, we have that $\varphi(F',F_1)=\varphi'(\pi_\ast'(F'),F_1)$ for all $F_1\in\bD(X_1)$ and $F'\in\bD(\fD')$.
Then we obtain:

\begin{lemma}\label{lem: pi2 lower star}
In the setting of the proof of Theorem~\ref{cor: existence of resolution}, let $\fD_{part}\coloneqq\dgPerf(X_1)\times_{\varphi'}\dgPerf(X')$ and let $\pi_{2\ast}$ be the right adjoint of $\pi_2^\ast\colon\bD(\fD_{part})\to\bD(\fD)$. Then, for every $G=(G_1,G',\mu_G)\in\bD(\fD)$, there is an isomorphism
$$
\pi_{2\ast}(G_1,G',\mu_G)\simeq(G_1,\pi'_\ast G',\mu_G).
$$
 In particular, $\pi_{2\ast}$ restricts to a functor
$$
\pi_{2\ast}\colon\cD\to\cD_{part}^b\coloneqq\langle\Db(X_1),\Db(X')\rangle\subset\bD(\fD_{part}).
$$
Here $\cD_{part}^b$ is glued along the functor $j_{1\ast}j'^\ast\colon\Db(X')\to\Db(X_1)$ (see \cite[Proposition~4.6]{kuznetsov2015categorical} and Lemma~\ref{j'*_preserve_boundedness}).
\end{lemma}

\begin{proof}
Given $\bar{G}\coloneqq(G_1,\pi'_\ast G',\mu_G)\in\bD(\fD_{part})$ and $F=(F_1,F_{X'},\mu'_F)\in\bD(\fD_{part})$ we have the commutative diagram
\[
\begin{tikzcd}[column sep=huge]
\substack{\Hom_{\bD(X_1)}(F_1,G_1) \oplus \Hom_{\bD(\fD')}(\pi'^\ast F_{X'},G')} \arrow[r, "{(\mu_G,\,-c(\mu'_{F}))}"] \arrow[d, "\rotatebox{90}{$\sim$}"'] & \Hom_{\bD(X_1)}(F_1,j_{1\ast}j'^\ast\pi'_\ast G') \arrow[d, "\rotatebox{90}{$\sim$}"'] \\
\substack{\Hom_{\bD(X_1)}(F_1,G_1) \oplus \Hom_{\bD(X')}(F_{X'},\pi'_\ast G')} \arrow[r, "{(\mu_G,\,-\mu'_F)}"] & \Hom_{\bD(X_1)}(F_1,j_{1\ast}j'^\ast\pi'_\ast G'),
\end{tikzcd}
\]
that induces natural quasi-isomorphisms between the cones of the horizontal arrows. By \eqref{eq:hom of gluing}, these correspond to $\Hom_{\bD(\fD)}(\pi_2^\ast F,G)\simeq \Hom_{\bD(\fD_{part})}(F,\bar{G})$. Therefore $\pi_{2\ast}G\simeq \bar{G}$. The last assertion follows from $\pi'_\ast(\cD')\subset\Db(X')$.


\end{proof}

Now we compute the right adjoint $\pi_{1\ast}$ for the partial dg-resolution $\pi^\ast_1\colon\dgPerf(X)\to\dgPerf(X_1)\times_{\varphi'}\dgPerf(X')$ from Lemma \ref{lem: partial dg}. Given $(G_1,G_{X'},\mu'_G)\in\dgPerf(X_1)\times_{\varphi'}\dgPerf(X')$, let $\hat{\mu}_G$ be the image of $\mu'_G$ 
under the composition
\begin{equation*}\label{eq: track of gluing}
        \Hom_{\Db(X_1)}( G_1,j_{1\ast}j'^\ast G_{X'})\rightarrow\Hom_{\Db(X)}(i_{1\ast} G_1,i'_{\ast}(G_{X'}\otimes_{\cO_{X'}}j'_{\ast} \cO_{Z'}))\rightarrow\Hom_{\Db(X)}(i_{1\ast} G_1,i'_{\ast}(G_{X'}(-Z')[1])).
    \end{equation*}
To construct the left arrow, we first apply $i_{1\ast}$ and then use
the projection formula: 
\[
  i_{1\ast}j_{1\ast}{j'}^\ast G_{X'}
  \simeq i'_{\ast}j'_{\ast}{j'}^\ast G_{X'}
  \simeq i'_{\ast}(G_{X'}\otimes_{\cO_{X'}}j'_{\ast}\cO_{Z'}).
\]The right arrow is induced by $i'_{\ast}(\mathrm{id}_{G_{X'}}\otimes\delta)$, where $\delta$ is the connecting morphism in the triangle
\[
  \cO_{X'}(-Z')\longrightarrow\cO_{X'}
  \longrightarrow j'_{\ast}\cO_{Z'}
  \xrightarrow{\delta}\cO_{X'}(-Z')[1].
\]


\begin{proposition}
    \label{eq: functor pi_ast}
    The right adjoint $\pi_{1\ast}\colon\bD(\fD_{part})\to \bD(X)$ of $\pi^\ast_1$ acts on objects by:
    \begin{equation}
    \pi_{1\ast}(G_1,G_{X'},\mu'_G)\simeq \Cone \left(i_{1\ast}G_1 [-1]\xrightarrow{\hat{\mu}_G[-1]}i'_{\ast}\left(G_{X'}(-Z'
    )\right)\right).
\end{equation}

 In particular, $\pi_{1\ast}$ restricts to a functor 
$$
\pi_{1\ast}\colon\cD_{part}^b\coloneqq\langle\Db(X_1),\Db(X')\rangle\to\Db(X).
$$

\end{proposition}

\begin{proof}
Given $F\in\Perf(X)$ and $G=(G_1,G_{X'},\mu'_G)\in\cD_{part}$, consider the commutative diagram
\[
\begin{tikzcd}[column sep=6em]
\substack{\Hom_{\Db(X_1)}(i_1^\ast F,G_1) \oplus \Hom_{\Db(X')}(i'^\ast F,G_{X'})}
  \arrow[r, "{(\mu'_G,\,-1_{t^\ast F})}"] \arrow[d, "\wr"']
& \Hom_{\Db(X_1)}(i_1^\ast F,j_{1\ast}j'^\ast G_{X'}) \arrow[d, "\wr"] \\
\substack{\Hom_{\Db(X)}(F,i_{1\ast}G_1)\oplus \Hom_{\Db(X)}(F,i'_{\ast}G_{X'})}
  \arrow[r, "{(i_{1\ast}\mu'_G,\,-i'_{\ast}(u_{G_{X'}}))}"]
& \Hom_{\Db(X)}(F,i_{1\ast}j_{1\ast}j'^\ast G_{X'}),
\end{tikzcd}
\]
where the vertical arrows are the adjunction quasi-isomorphisms, which are natural in $F$. Here $u_{G_{X'}}\colon G_{X'}\to j'_{\ast}j'^\ast G_{X'}$ is the unit of adjunction, and one observes that $i_{1\ast}j_{1\ast}j'^\ast G_{X'}\simeq i'_{\ast}j'_{\ast}j'^\ast G_{X'}\simeq i'_{\ast}(G_{X'}\otimes j'_{\ast}\cO_{Z'})$. By \eqref{eq:hom of gluing}, the homotopy fiber of the upper row is $\Hom_{\cD_{part}}(\pi^\ast_1 F,G)$. Therefore, the adjunction reduces to proving that the homotopy fiber of the lower row is $\Hom_{\Db(X)}(F,\Cone(\hat{\mu}_G[-1]))$.

Moreover, $i'_{\ast}\left(G_{X'}(-Z')[1]\right)\simeq\Cone\left(i'_{\ast}G_{X'}\rightarrow i'_{\ast}\left(G_{X'}\otimes j'_{\ast}\cO_{Z'}\right)\right)$ and, using the octahedral axiom, one can rewrite 
\[
\Cone(\hat{\mu}_G[-1])\simeq\Cone\left(i_{1\ast}G_1\oplus i'_{\ast}G_{X'}\rightarrow i'_{\ast}(G_{X'}\otimes j'_{\ast}\cO_{Z'})\right)[-1].
\]
Applying the functor $\Hom_{\Db(X)}(F,-)$, we obtain the desired homotopy fiber.
\end{proof}

The previous results imply the existence of the following diagram:

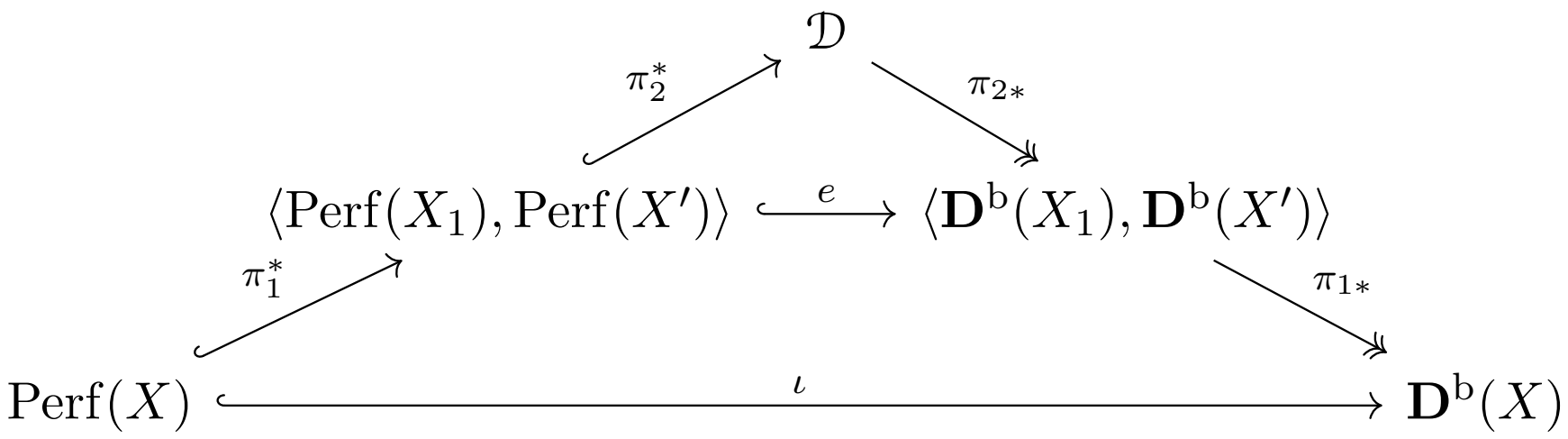
\begin{equation}\label{Pyramid}
\begin{tikzcd}[column sep=0.5em]
        &                                      & {\cD} \arrow[rd, two heads, "\pi_{2\ast}"] &                          &    \\
                    & {\langle \Perf(X_1),\Perf(X')\rangle} \arrow[ru, hook, "\pi_{2}^\ast"] \arrow[rr, hook, "e"] &                          & {\langle \Db(X_1),\Db(X')\rangle} \arrow[rd, two heads, "\pi_{1\ast}"] &    \\
{\Perf(X)} \arrow[ru, hook, "\pi_{1}^\ast"] \arrow[rrrr, hook,"\iota"]&                                      &                          &                          & {\Db(X)}
\end{tikzcd}
\end{equation} 

where $e\colon \fD_{part}\coloneqq\dgPerf(X_1)\times_{\varphi'} \dgPerf(X') \to \fD_{part}^b\coloneqq\Db(X_1)\times_{\varphi'} \fD^b(X')$ denotes the canonical embedding.

\begin{lemma}
\label{weak crepant lemma}
 Let $\pi^\ast_1\colon\dgPerf(X)\to\fD_{part}$ be the partial dg-resolution from Lemma \ref{lem: partial dg} and let $\pi_{1\ast}$ be its right adjoint. Consider the embedding $e\colon \fD_{part}\coloneqq\dgPerf(X_1)\times_{\varphi'} \dgPerf(X') \to \fD_{part}^b\coloneqq\Db(X_1)\times_{\varphi'} \Db(X')$. Then $\pi_{1\ast}$ is also left adjoint to $e\pi^\ast_1$, meaning that 
    $$\Hom_{\Db(X)}(\pi_{1\ast}F,\iota(G))\simeq \Hom_{\cD_{part}^b}(F,e\pi^\ast_1 G)$$
    for every $F\in\cD_{part}^b$ and $G\in\Perf(X)$. 
\end{lemma}

\begin{proof}
By \eqref{eq:hom of gluing}, we need to show that, for any $F=(F_1,F_{X'},\mu'_F)\in\cD^b_{part}$ and $G\in\Perf(X)$, we have the following distinguished triangle in $\Db(k)$, functorial in $F$ and $G$:
$$\Hom_{\Db(X)}(\pi_{1\ast} F,G)\rightarrow \Hom_{\Db(X_1)}(F_1,i_1^\ast G)\oplus \Hom_{\Db(X')}(F_{X'},i'^\ast G)\xrightarrow{( 1_{t^\ast G},-\mu'_F) }\Hom_{\Db(Z')}(j_1^\ast F_1,j'^\ast i'^\ast G)$$
This follows from the following commutative diagram, whose rows and outer columns are distinguished triangles, functorial in $F$ and $G$:

\begin{center}
\begin{tikzcd}
{\Hom_{\Db(X)}(i_{1\ast}F_1,G)} \arrow[r] \arrow[d] 
& {\Hom_{\Db(X)}(\pi_{1\ast} F,G)} \arrow[r] \arrow[d] 
& {\Hom_{\Db(X)}(i'_{\ast}F_{X'}(-Z'),G)} \arrow[d, Rightarrow, no head] \\
{\Hom_{\Db(X_1)}(F_1,i_1^\ast G)} \arrow[r] \arrow[d] 
& {\substack{
\Hom_{\Db(X_1)}(F_1,i_1^\ast G)\\
\oplus\\
\Hom_{\Db(X')}(F_{X'},i'^\ast G)
}} \arrow[r] \arrow[d] 
& {\Hom_{\Db(X')}(F_{X'},i'^\ast G)} \arrow[d] \\
{\Hom_{\Db(X_1)}(F_1,i_1^\ast G\otimes j_{1\ast}\cO_{Z'})} \arrow[r]           
& {\Hom_{\Db(Z')}(j_1^\ast F_1,j'^\ast i'^\ast G)} \arrow[r]           
& {0.}
\end{tikzcd}
\end{center}
Here Proposition \ref{eq: functor pi_ast} gives the upper row. The isomorphism $i_1^!(-)\simeq i_1^\ast(-)\otimes\cO_{X_1}(-Z')$  gives the left column and $i'^!(-)\simeq i'^\ast(-)\otimes\cO_{X'}(-Z')$ the right one. For the lower row, it suffices to show that $i_1^\ast G\otimes j_{1\ast}\cO_{Z'}\simeq j_{1\ast} j'^\ast i'^\ast G$, which holds by the commutativity of diagram \eqref{diag: X1-X2 diagram} and the projection formula.
\end{proof}

\begin{proof}[Proof of Theorem \ref{thm: weak crepancy}]
    We show by induction on the number of components that $\pi_\ast$ is also left adjoint to $\pi^\ast$, in the sense that for every $F\in\cD$ and $G\in\Perf(X)$ we have natural quasi-isomorphisms $$\Hom_{\Db(X)}(\pi_{\ast}F,\iota(G))\simeq \Hom_{\cD}(F,\pi^\ast G).$$

We look at diagram \eqref{Pyramid} and recall that $\pi_2^\ast(H_1,H_{X'},\mu'_H)=( H_1,\pi'^\ast H_{X'},c(\mu'_H))$,  where the functor $\pi'^\ast\colon\Perf(X')\to\cD'$ gives a weakly crepant categorical resolution of $X'$ by the induction hypothesis. Given $H=(H_1,H_{X'},\mu'_H)\in\langle \Perf(X_1),\Perf(X')\rangle$ and $F=(F_1,F',\mu_F)\in\cD$, we have the commutative diagram 

\begin{equation}
\begin{tikzcd}[column sep=huge]
\Hom_{\Db(X_1)}(F_1,H_1)\oplus \Hom_{\cD'}(F',\pi'^\ast H_{X'}) \arrow[r, "{(c(\mu'_H), -\mu_F)}"] \arrow[d, "\rotatebox{90}{$\sim$}"'] & \varphi(\pi'^\ast H_{X'},F_1) \arrow[d, "\rotatebox{90}{$\sim$}"'] \\
\Hom_{\Db(X_1)}(F_1,H_1)\oplus \Hom_{\Db(X')}(\pi'_{\ast}F', H_{X'}) \arrow[r, "{(\mu'_H, -\mu_F)}"] & \varphi'(H_{X'},F_1).
\end{tikzcd}
\end{equation}

 Here the right-hand terms of the two rows coincide by construction, and weak crepancy of $\pi'^\ast$ implies that 
 $\Hom_{\cD'}(F',\pi'^\ast H_{X'})\simeq \Hom_{\Db(X')}(\pi'_{\ast}F', H_{X'})$. This induces natural quasi-isomorphisms between the cones of the horizontal arrows, which, by \eqref{eq:hom of gluing}, correspond to $\Hom_{\cD}(F,\pi_2^\ast H)\simeq \Hom_{\cD_{part}^b}(\pi_{2\ast} F, e( H))$. Hence, we have $\Hom_{\cD}(F,\pi_2^\ast\pi_1^\ast G)\simeq \Hom_{\cD_{part}^b}(\pi_{2\ast}F,e\pi_1^\ast G)\simeq \Hom_{\Db(X)}(\pi_{1\ast}\pi_{2\ast}F,\iota(G))$ for all $F\in\cD$ and $G\in\Perf(X)$. Here the last isomorphism follows from Lemma \ref{weak crepant lemma} applied to the functor $\pi_1^\ast$.
\end{proof}

\textbf{Notation:} From now on, given an snc variety $X$, we refer to the construction of Theorem \ref{cor: existence of resolution} as \textit{the crepant categorical resolution of $X$}.

We conclude the section with two remarks about this construction:

\begin{remark}\label{rmk: generalized pi_ast}
    Let $I_k\colon\Db(X_k)\to\cD$ be the embedding of the $k$-th component of the semiorthogonal decomposition and $i_k\colon X_k\to X$ the natural closed embedding. One checks by induction that, for any $F\in\Db(X_k)$, one has $\pi_\ast I_k(F)\simeq i_{k\ast}(F\otimes\cO_{X_k}(\sum_{l<k} -(X_l\cap X_k)))\in\Db(X)$.
\end{remark}

\begin{remark}
\label{rmk: no triple intersection}
    Assume that $X=\bigcup_{i=1}^r X_i$ has no triple intersections, i.e.\ $\bigcup_{i>j>k} (X_i\cap X_j\cap X_k)=\emptyset$. Let $X_{ik}\coloneqq X_i\cup_{Z_{ik}}X_k$ where $Z_{ik}\coloneqq X_i\cap X_k$. Then one can construct a fully faithful embedding from the categorical resolution of $X_{ik}$ into that of $X$.
    
    In fact, one can show that, for $i<k$, the gluing between the components $\Db(X_i),\Db(X_k)\subset\cD$ is given by $j_{i\ast}j_k^\ast\colon\Db(X_k)\to\Db(X_i)$, where $j_i\colon Z_{ik}\to X_{i}$ and $j_k\colon Z_{ik}\to X_{k}$ are the inclusions.  Let us check this for $k>i=1$. In this case the bimodule is given by $\Db(X_k)\xrightarrow{I_{k}}\cD'\xrightarrow{j_{1\ast}j'^\ast\pi_\ast'}\Db(X_1)$ where $j'\colon X_1\cap X'\to X'\coloneqq \bigcup_{i=2}^r X_i$ and $\pi_\ast'\colon\cD'\to \Db(X')$ comes from the categorical resolution of $X'$.   
    Consider the open subset $U\coloneqq X'\setminus (\cup_{i\neq 1, k}X_i)$ and its inclusion $j_U\colon U\to X'$. Then the bimodule factors as $\Db(X_k)\xrightarrow{\pi'_\ast I_ {k}}\Db(X')\xrightarrow{j_U^\ast}\Db(U)\xrightarrow{j'^\ast_{|U}} \Db(X_1\cap X_k)\xrightarrow{j_{1\ast}}\Db(X_1)$ and, from the previous remark, one observes that $j^{'\ast}_{|U}j^\ast_U\pi'_\ast I_k(F)\simeq j^{'\ast}_{|U}j_U^\ast i_{k\ast}(F\otimes\cO_{X_k}(\sum_{1<l<k} -(X_l\cap X_k)))\simeq j_k^\ast(F)\in\Db(X_1\cap X_k)$, as desired. Here the last isomorphism uses that the twist becomes trivial when restricted to $U$.
\end{remark}

\section{Localization and $t$-structure}

In this section we show that the functor $\pi_\ast:\cD\to \Db(X)$ is $t$-exact with respect to a glued $t$-structure and that it is a Verdier localization.  We first construct a $t$-structure on the crepant resolution $\cD$ in the case when $X=X_1\cup_Z X_2$ has only two components, which we treat in detail, and then obtain the general result by induction.

We begin by recalling how $t$-structures can be glued. Given a triangulated category $\cT$ and an admissible subcategory $i_\ast\colon\cT_0\subset\cT$ with left and right adjoints $i^\ast$ and $i^!$, one obtains a recollement \cite[Remark 1.4.8]{beilinson1982analysis} 
\begin{equation}
\def\bendangle{25}
\begin{tikzcd}[column sep=7em, row sep=6em]\label{recollement diagram}
\cT_0
  \arrow[r, "i_*"]
&
\cT
  \arrow[l, bend right=\bendangle, "i^!"']
  \arrow[l, bend left=\bendangle, "i^*"]
  \arrow[r, "j^*"]
&
\cT/\cT_0
  \arrow[l, bend right=\bendangle, "j_*"']
  \arrow[l, bend left=\bendangle, "j_!"]
\end{tikzcd}
\end{equation}
where $j_\ast$ and $j_!$ embed $\cT/\cT_0$ as the right and left orthogonals of $\cT_0$, respectively. 
By \cite[Thm. 1.4.10]{beilinson1982analysis}, $t$-structures on $\cT_0$ and $\cT/\cT_0$ induce a glued $t$-structure on $\cT$. 

Our goal is to build a $t$-structure on $\cD$ which makes the functor $\pi_\ast$ $t$-exact with respect to the canonical $t$-structure on $\Db(X)$. Since $\Db(X_1)$ and $\cD$ are smooth and proper, $\Db(X_1)$ is admissible and all six functors exist. We now compute explicitly the ones relevant for our purposes:
\begin{align*}
   & I_{1}\colon\Db(X_1)\to \cD, F\mapsto(F,0,0)\hspace{2cm} &I_{2}\colon \Db(X_2)\to \cD, F\mapsto(0,F,0)  \\
   & I_1^\ast\colon\cD \to \Db(X_1), (F_1,F_2,\mu_F)\mapsto F_1 \hspace{2cm} & I_2^!\colon\cD \to \Db(X_2), (F_1,F_2,\mu_F)\mapsto F_2 \\
    &I_1^!\colon\cD\to\Db(X_1), (F_1,F_2,\mu_F)\mapsto \Cone(F_1\xrightarrow{\mu_F}j_{1\ast}j_2^\ast F_2)[-1]. & 
\end{align*}
Note that, despite the confusing notation, $I_2^!$ plays the role of $j^\ast$ and $I_{2}$ that of $j_!$ in diagram \eqref{recollement diagram}.

Starting from the canonical $t$-structures on the semiorthogonal components, the recollement \cite[Thm. 1.4.10]{beilinson1982analysis} yields the $t$-structure
\begin{align}
    \label{recollement}
    \cD^{\leq 0}=\lbrace F\in\cD | I_1^\ast F\in\Db(X_1)^{\leq 0} \text{ and } I_2^! F\in\Db(X_2)^{\leq 0}\rbrace\\
    \cD^{\geq 0}=\lbrace F\in\cD | I_1^!F\in\Db(X_1)^{\geq 0} \text{ and } I_2^! F\in\Db(X_2)^{\geq 0}\rbrace
\end{align}
which we denote by $\tau_\cD$.

\begin{proposition}
    Let $X=X_1\cup_Z X_2$ be an snc variety and $\tau_\cD$ be the $t$-structure obtained by recollement on  its crepant categorical resolution $\cD$. Then the heart of the $t$-structure is formed by the following objects: 
    \begin{equation}
    \label{heart}
    \cD^\heartsuit=\lbrace F\in\cD \mid F_2\in \Db(X_2)^\heartsuit, F_1\in \Db(X_1)^{[-1,0]} \text{ and } \mu_F^{(-1)}\colon \cH^{-1}(F_1) \to \cH^{-1}(j_{1\ast}j_2^\ast F_2)  \text{ is injective}\rbrace.
\end{equation}
\end{proposition}

\begin{proof}
Consider  $F=(F_1,F_2,\mu_F)\in\cD^\heartsuit\coloneqq\cD^{\leq 0}\cap \cD^{\geq 0}$. First, we have  $F_2\in\Db(X_2)^\heartsuit$ and $F_1\in \Db(X_1)^{\leq 0}$. It remains to impose the condition $I_1^! F\in \Db(X_1)^{\geq 0}$. By construction,  we have the triangle 
\begin{equation}
\label{triangle right proj}
j_{1\ast}j_2^\ast F_2[-1] \rightarrow I_1^!F\rightarrow F_1 \xrightarrow{\mu_F} j_{1\ast}j_2^\ast F_2 .
\end{equation}
Since $j_2\colon Z\to X_2$ is a regular closed immersion of a divisor, the functor $j_2^\ast$ has cohomological amplitude $[-1,0]$. Therefore, since $F_2$ is a sheaf, the first term is concentrated in degrees $0$ and $1$, while the fourth one is concentrated in degrees $-1$ and $0$. The long exact sequence of cohomology reads:
\begin{equation*}
\cdots \rightarrow 0\rightarrow \cH^{-1}(I_1^!F) \rightarrow \cH^{-1}(F_1) \xrightarrow{\mu_F^{(-1)}}\cH^{-1}(j_{1\ast}j_2^\ast F_2)\rightarrow\cH^0 (I_1^!F)\rightarrow \cdots
\end{equation*}

By exactness, we conclude that $F_1\in\Db(X_1)^{[-1,0]}$ and that the morphism $\mu_F^{(-1)}$ is injective.
\end{proof}

\begin{remark}
\label{rmk: extensions in heart}Note that any object obtained as an extension of objects of $\Db(X_1)^\heartsuit$ and $\Db(X_2)^\heartsuit$ lies in $\cD^\heartsuit$.
\end{remark}

\begin{proposition}\label{t-exactness for two components}

    In the case of two components, the functor  $\pi_\ast\colon\cD\to \Db(X)$ is $t$-exact with respect to $\tau_\cD$ and the canonical $t$-structure on $\Db(X)$.
\end{proposition}

\begin{proof}
Since both $t$-structures are bounded, it suffices to check that the functor $\pi_\ast$ sends $\cD^\heartsuit$ to $\Db(X)^\heartsuit$. Every $F=(F_1,F_2,\mu_F)\in\cD^\heartsuit$ fits into the triangle
\begin{equation*}
    (0,F_2,0)\rightarrow F\rightarrow (F_1,0,0)\xrightarrow{\mu_F} (0,F_2[1],0),
\end{equation*}
whose image under $\pi_\ast$ is
\begin{equation*}
    i_{2\ast}F_2(-Z)\rightarrow \pi_\ast F \rightarrow i_{1\ast}F_1 \xrightarrow{\hat{\mu}_F} i_{2\ast}F_2(-Z)[1]
\end{equation*}
where the first term is concentrated in degree $0$ and the third one in degrees $[-1,0]$. Taking cohomology, we see that $\pi_\ast F\in\Db(X)^\heartsuit$ if and only if the map of sheaves $\cH^{-1}(i_{1\ast}F_1)\xrightarrow{\hat{\mu}_F^{(-1)}}i_{2\ast}F_2(-Z)$ is injective. 
Recall that $\hat{\mu}_F$ is obtained from $\mu_F\in\Hom_{\Db(X_1)}(F_1,j_{1\ast}j^\ast_2 F_2)$ through the chain:
\begin{equation}
\Hom_{\Db(X_1)}(F_1,j_{1\ast}j^\ast_2 F_2)\xrightarrow{i_{1\ast}}\Hom_{\Db(X)}(i_{1\ast}F_1,i_{2\ast}(F_2{\otimes}j_{2\ast}\cO_Z))\xrightarrow{\delta}
\Hom_{\Db(X)}(i_{1\ast}F_1,i_{2\ast}(F_2{\otimes}\cO_{X_2}(-Z))[1])
\end{equation}

Since $\mu_F^{(-1)}$ is an injective morphism of sheaves and $i_{1\ast}$ is an exact functor, $i_{1\ast}\mu_F^{(-1)}$ is injective. 
We then compose with $\id_{F_2}\otimes\delta$, where $\delta\colon j_{2\ast}\cO_Z\simeq[\cO_{X_2}(-Z)\to\cO_{X_2}]\to\cO_{X_2}(-Z)[1]$ is the identity on the term in degree $-1$. Since $F_2$ is a sheaf, we have $F_2\overset{\bL}{\otimes}j_{2\ast}\cO_Z\simeq[F_2(-Z)\to F_2]$, so $\cH^{-1}(\id_{F_2}\otimes\delta)$ is the inclusion $\ker(F_2(-Z)\to F_2)\hookrightarrow F_2(-Z)$, which is injective.
Therefore, $\hat{\mu}_F^{(-1)}$ is an injective morphism of sheaves, which proves that $\pi_\ast F\in\Db(X)^\heartsuit$.
\end{proof}

The previous result generalizes to an arbitrary number of components. For this we need the following lemma:

\begin{lemma}
\label{inductive t struxture}
   Consider two categories $\cD=\langle\cA,\cB\rangle$ and $\Tilde{\cD}=\langle\cA,\Tilde{\cB}\rangle$ with gluing bimodules $\varphi$ and $\Tilde{\varphi}$. Assume that  $\varphi(F_B,-)$ and $\Tilde{\varphi}(\Tilde{F}_B,-)$ are representable for all $F_B\in\cB$ and $\Tilde{F}_B\in\Tilde{\cB}$. Consider a functor $\pi_\cB\colon\Tilde{\cB}\to\cB$ such that there exists an isomorphism $c\colon\Tilde{\varphi}(-,-)\xrightarrow{\sim}\varphi(\pi_\cB(-),-)$ of $(\Tilde{\cB}^{op}\otimes\cA)$-dg-modules. Assume that there exist $t$-structures $\tau_\cA,\tau_\cB$ and $\tau_{\Tilde{\cB}}$ making $\pi_\cB$ $t$-exact. Let $\pi\colon\Tilde{\cD}\to\cD$ be a functor such that $\pi(F_A,\Tilde{F}_B,\Tilde{\mu}_F)=(F_A,\pi_\cB(\Tilde{F}_B),c(\Tilde{\mu}_F))$.
Then $\pi$ is $t$-exact with respect to the $t$-structures $\tau_{\Tilde{\cD}},\tau_\cD$ obtained by recollement  on $\Tilde{\cD}$ and $\cD$.
\end{lemma}

\begin{proof}
Since the gluing bimodules are representable, $\cA$ is admissible in both $\cD$ and $\tilde{\cD}$. Hence, we can consider the $t$-structures $\tau_{\Tilde{\cD}}$ and $\tau_\cD$ obtained by recollement. By \eqref{recollement}, an object $\Tilde{F}\in\Tilde{\cD}$ belongs to $\Tilde{\cD}^{\leq 0}$ if and only if its projections $F_A, \Tilde{F}_B$ belong to $\cA^{\leq 0}$ and $\Tilde{\cB}^{\leq 0}$, respectively. Since $\pi_\cB$ is $t$-exact, the projections of $\pi(\Tilde{F})$ also belong to $\cA^{\leq 0}$ and $\cB^{\leq 0}$, showing that $\pi(\Tilde{\cD}^{\leq 0})\subset \cD^{\leq 0}$.

   By assumption, there exist functors
    \begin{align*}
    \Tilde{\phi}\colon \Tilde{\cB}\to\cA \hspace{1cm}\text{\, such that\,}\hspace{1 cm}\Hom_{\cA}(F_A,\Tilde{\phi}(\Tilde{F}_B))\simeq \Tilde{\varphi}(\Tilde{F}_B,F_A)\\
    \phi\colon\cB\to\cA\hspace{1cm}\text{\, such that\,}\hspace{1 cm}\Hom_{\cA}(F_A,\phi(F_B))\simeq \varphi(F_B,F_A) 
\end{align*}
and $c$ induces an isomorphism $\bar{c}\colon\Tilde{\phi}\xrightarrow{\sim}\phi\circ\pi_\cB$. Now let $\Tilde{F}\in\Tilde{\cD}^{\geq 0}$. The $t$-exactness of $\pi_\cB$ again implies that the projection of $\pi(\Tilde{F})$ to the second component lies in $\cB^{\geq0}$. For the remaining condition, we look at a triangle analogous to \eqref{triangle right proj}. More concretely, $\Tilde{F}$ can be written as $(F_A,\Tilde{F}_B,\Tilde{\mu}_F)$ for some $\Tilde{\mu}_F\in\Tilde{\varphi}(\Tilde{F}_B,F_A)$. Therefore, we have a triangle
    \begin{equation}
        \Tilde{I_1}^!\Tilde{F}\rightarrow F_A \xrightarrow{\Tilde{\mu}_F} \Tilde{\phi}(\Tilde{F}_B),
    \end{equation}
    while for the image we have
 \begin{equation}
        I_1^!\pi(\Tilde{F})\rightarrow F_A\xrightarrow{\bar{c}\circ\Tilde{\mu}_F} \phi\circ\pi_\cB(\Tilde{F}_B).
    \end{equation}
Hence $\Tilde{I_1}^!\Tilde{F}\simeq I_1^!\pi(\Tilde{F})$; therefore, if $\Tilde{I_1}^!\Tilde{F}\in\cA^{\geq 0}$, then also $I_1^!\pi(\Tilde{F})\in\cA^{\geq 0}$, showing that $\pi(\Tilde{\cD}^{\geq 0})\subset\cD^{\geq 0}$.
\end{proof}

\begin{theorem}\label{thm: t-structure}
    Let $X=\bigcup_{i=1}^r X_i$ be a simple normal crossing variety and let $\pi_\ast\colon\cD\to\Db(X)$ be its crepant categorical resolution. Then $\cD$ admits a $t$-structure $\tau_\cD$ for which the functor $\pi_\ast$ is $t$-exact with respect to the canonical $t$-structure on $\Db(X)$.
\end{theorem}

\begin{proof}
 We prove it by induction on the number of components. Recall diagram \eqref{Pyramid}:
 
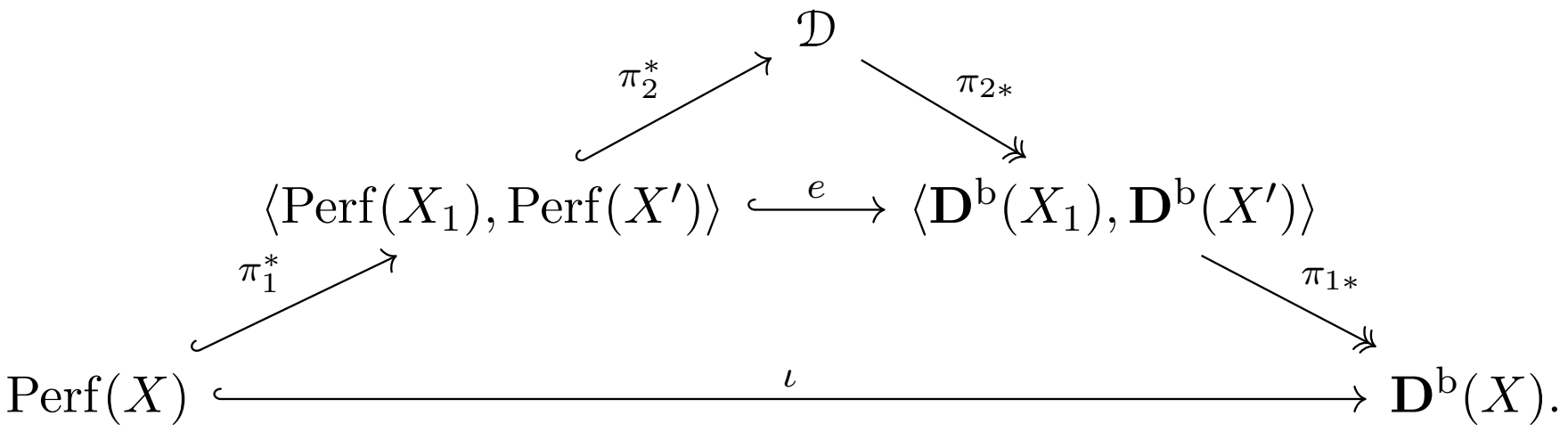
 \begin{equation*}
\begin{tikzcd}[column sep=0.5em]
        &                                      & {\cD} \arrow[rd, two heads, "\pi_{2\ast}"] &                          &    \\
                    & {\langle \Perf(X_1),\Perf(X')\rangle} \arrow[ru, hook, "\pi_{2}^\ast"] \arrow[rr, hook, "e"] &                          & {\langle \Db(X_1),\Db(X')\rangle} \arrow[rd, two heads, "\pi_{1\ast}"] &    \\
{\Perf(X)} \arrow[ru, hook, "\pi_{1}^\ast"] \arrow[rrrr, hook,"\iota"]&                                      &                          &                          & {\Db(X).}
\end{tikzcd}
\end{equation*}
Here $\cD=\langle\Db(X_1),\cD'\rangle$ where $\cD'$ is the crepant resolution of $X'=\bigcup_{i=2}^rX_i$, and we denote its gluing bimodule by $\varphi$. Let us denote by $\varphi'$ the gluing bimodule of $\langle\Db(X_1),\Db(X')\rangle$. By the induction hypothesis, there is a $t$-structure on $\cD'$ for which the functor $\pi_\ast'\colon\cD'\to\Db(X')$ 
is $t$-exact. Moreover, note that $\varphi(F',F_1)=\varphi'(\pi_\ast'(F'),F_1)$
and, by Lemma \ref{lem: pi2 lower star}, $\pi_{2\ast}$ is given by
\begin{equation}
    \pi_{2\ast}(F_1,F',\mu_F)\simeq(F_1,\pi'_\ast F',\mu_F).
\end{equation}
Furthermore, the gluing bimodules are representable. Hence, applying Lemma \ref{inductive t struxture}, we obtain the $t$-exactness of $\pi_{2\ast}$. 

On the other hand, note that the proofs of Propositions \ref{eq: functor pi_ast} and \ref{t-exactness for two components} do not require the smoothness of the second component and hence can be applied verbatim to show that $\pi_{1\ast}$ is $t$-exact for the glued $t$-structure on $\langle\Db(X_1),\Db(X')\rangle$. Therefore, we obtain the $t$-exactness of $\pi_\ast=\pi_{1\ast}\pi_{2\ast}$ for a $t$-structure $\tau_\cD$ on $\cD$ constructed inductively by recollement.
\end{proof}

This theorem will allow us to show that $\pi_\ast$ is a Verdier localization; for that, we need the following generalization of a result of Pavi\'c and Shinder \cite[Lemma 2.32]{pavic2021k}.

\begin{lemma} \label{generalized Pavic-Shinder}
Let $\pi_\ast\colon\cT\to\cS$ be an exact functor of triangulated categories admitting a left adjoint $\pi^\ast$ with $\pi_\ast\pi^\ast\simeq\id$. Assume that $\mathcal T$ and $\mathcal S$ carry $t$-structures for which every object is bounded above, and that $\pi_\ast$ is $t$-exact. Let $\mathcal T^b\subset\mathcal T$ and $\mathcal S^b\subset\mathcal S$ be the full subcategories of bounded objects. Then the restriction $\pi_\ast\colon\mathcal T^b\to\mathcal S^b$ is a Verdier localization.
\end{lemma}
\begin{proof}
    The argument of \cite[Lemma 2.32]{pavic2021k} applies verbatim to this case.
\end{proof}

\begin{corollary}
\label{corollary localization}
    Let $X=\bigcup_{i=1}^r X_i$ be a simple normal crossing variety and let $\pi_\ast\colon\cD\to\Db(X)$ be its crepant categorical resolution. Then $\pi_\ast\colon\cD\to \Db(X)$ is a Verdier localization.
\end{corollary}

\begin{proof}

Define $\cD^-$ as the smallest triangulated subcategory of $\bD(\fD)$ which contains all complexes $K^\bullet \in\bD^-(\operatorname{Coh}(X_i))$ for all components $X_i$.  Using Remark \ref{rmk: generalized pi_ast}, one checks that $\pi_\ast\colon\bD(\fD)\to\bD(X)$ preserves bounded above complexes, since pushforwards preserve coherent bounded above complexes in the case of closed immersions. Hence, one can inductively construct $\cD^-$  as a gluing of $ \bD^-(\Coh(X_1))$  and   $\cD'^-$ along the bimodule induced by $j_{1\ast}j'^\ast\pi'_\ast\colon \cD'^-\to\bD^-(\Coh(X_1))$ where $j_1\colon X_1\cap X'\to X_1$ and $j'\colon X_1\cap X'\to X'$.
One observes that $\cD\subset\cD^-$.

Since all the functors involved in the construction of the $t$-structure $\tau_\cD$ of Theorem \ref{thm: t-structure} preserve bounded above complexes, one can carry out the same strategy and construct a $t$-structure $\tau_{\cD^-}$ on $\cD^-$ that restricts to $\tau_\cD$ on $\cD$. Moreover, one can check that $\pi_\ast\colon\cD^-\to\bD^-(X)$ is $t$-exact.

Finally, one checks inductively that $\cD=(\cD^-)^b$, where boundedness is taken with respect to $\tau_{\cD^-}$. 
Since objects in $(\cD^-)^\heartsuit$ have bounded components, we get that $\cD\supset(\cD^-)^b$ and Remark \ref{rmk: extensions in heart} implies $\cD\subset(\cD^-)^b$. The result then follows from Lemma \ref{generalized Pavic-Shinder} applied to $\cT=\cD^-$ and $\cS=\bD^-(X)$.
\end{proof}

\section{Describing the kernel}


In this section we describe the kernel of $\pi_\ast$, based on the work of Efimov \cite{efimov2020homotopy}. There, the author constructs smooth categorical compactifications, which can be thought of as dual, in some sense, to categorical resolutions, and studies their kernels. Moreover, his construction is based on the techniques of Kuznetsov and Lunts, and we show that the two constructions agree (see Proposition \ref{equivalence E-KL}).

Now, let $X$ be an snc variety with $r$ components and let $X'=\bigcup_{i=2}^{r}X_i$. Again, let us consider the diagram
\[
\begin{tikzcd}
  X' \arrow[d, "i'"'] & Z' \arrow[l, "j'"'] \arrow[d, "j_1"] \\
  X                   & X_1. \arrow[l, "i_1"']
\end{tikzcd}
\]

For $F\in \Db(Z') $, let $\mu_F^{can}\in \Hom_{\Db(X_1)}\left(j_{1\ast}F,j_{1\ast}j'^\ast j'_{\ast}F(Z')[-1]\right)\simeq \Hom_{\Db(X_1)}\left(j_{1\ast}F,j_{1\ast}j'^\ast j'_{!}F\right)$ be the morphism induced by the unit of adjunction $\id_{\Db(Z')}\to j'^\ast j'_!$. Then:

\begin{proposition}
\label{kernel of D+}
    Let $X=X_1\cup_{Z'} X'$ be an snc variety, where $X'\coloneqq\bigcup_{i=2}^rX_i$, and let $\cD_{part}$ be its partial categorical resolution. Then the kernel of $\pi_{1\ast}\colon\cD^b_{part}\to\Db(X)$ is generated by the image of a functor $\kappa\colon \Db(Z')\to \cD^b_{part}$ acting on objects by
        $$\kappa(F)= \left(j_{1\ast} F, j'_{\ast}F(Z')[-1], \mu_F^{can}\right).$$
         
 \end{proposition}

 This result is ultimately a consequence of \cite[Thm. 8.13]{efimov2020homotopy}. For the sake of completeness, we sketch Efimov's construction and result.

Consider the bimodule $\BimE\in(\Db(X_1)^{op}\otimes \Db(X'))$-dgm constructed in Example \ref{example: bim E} from the diagram
\[   \Db(X')\xleftarrow{j'_{\ast}} \Db(Z')\xrightarrow{j_{1\ast}} \Db(X_1).
\]

Following \cite[\S8.3, after diagram~(8.2)]{efimov2020homotopy}, we can construct a functor
\[
  \pi^E_*\colon
  \mathbf D^{\mathrm b}(X')\times_{\BimE}\mathbf D^{\mathrm b}(X_1)
  \longrightarrow \mathbf D^{\mathrm b}(X)
\]
in the following way. An object of $\mathbf D^{\mathrm b}(X')\times_{\BimE}\mathbf D^{\mathrm b}(X_1)$ is a triple $(G_{X'},G_1,\eta)$, where
\[
  \eta\in\operatorname{Hom}_{\Db(X')}(G_{X'},j'_{\ast}j_1^!G_1)
  \simeq\operatorname{Hom}_{\Db(X_1)}(j_{1\ast}{j'}^{\ast}G_{X'},G_1).
\]
Let $u\colon\operatorname{id}\to j'_{\ast}{j'}^{\ast}$ be the unit of the adjunction ${j'}^{\ast}\dashv j'_{\ast}$. We have the base change map
\begin{equation}\label{base_change_map}
  i_1^{\ast}i'_{\ast}\longrightarrow j_{1\ast}{j'}^{\ast}.
\end{equation}
Under the adjunction $i_1^{\ast}\dashv i_{1\ast}$, its value at $G_{X'}$ corresponds to
\[
  i'_{\ast}G_{X'}
  \xrightarrow{\ i'_{\ast}(u_{G_{X'}})\ }
  i'_{\ast}j'_{\ast}{j'}^{\ast}G_{X'}
  \simeq i_{1\ast}j_{1\ast}{j'}^{\ast}G_{X'}.
\]
Using this identification, we define
\[
  \pi^E_*(G_{X'},G_1,\eta)
  =\operatorname{Cone}\!\left(
    i'_{\ast}G_{X'}
    \xrightarrow{\ i_{1\ast}\eta\circ i'_{\ast}(u_{G_{X'}})\ }
    i_{1\ast}G_1
  \right).
\]

 \begin{proposition}[{cf.~\cite[Thm. 8.13]{efimov2020homotopy}}]
 \label{thm: efimov}
     The kernel of the functor $\pi^E_\ast$ is generated by the image of a functor $\kappa'\colon\Db(Z')\to\mathbf D^{\mathrm b}(X')\times_{\BimE}\mathbf D^{\mathrm b}(X_1)$ acting on objects by $\kappa'(F)=(j'_{\ast}F,j_{1\ast}F,\eta_F^{can})$, where the morphism $\eta_F^{can}\colon j_{1\ast}j'^\ast j'_{\ast}F\to j_{1\ast}F $ comes from the counit map. 
 \end{proposition}
 
 \begin{remark}
 Here we explain some important details of the proof. We use the notation $\Db_{Z'}(-)$ for $\Db(\operatorname{Coh}_{Z'}(-))$, where $\operatorname{Coh}_{Z'}(-)$ is the subcategory of coherent sheaves with support on $Z'$. First, by the definition of $\pi^E_*$, an object $(G,F,\eta)\in\ker\pi^E_*$ must satisfy $G\in \Db_{Z'}(X')$ and $F\in\Db_{Z'}(X_1)$, i.e.\ it must be (at least set-theoretically) supported on the intersection.
In particular, it is enough to understand the kernel of 
     \begin{equation}
         \pi^E_*\colon\cD_{Z'}\coloneqq \Db_{Z'}(X')\times_{\BimE}\Db(X_1)\to \Db_{X_1}(X).
     \end{equation}

     Moreover, $\Db_{Z'}(X')\simeq\colim_n \Db(Z'_n)$, where $Z'_n$ is the $n$-th thickening of $Z'$ in $X'$ \cite[Lemma 8.15]{efimov2020homotopy}. Analogously, $\Db_{X_1}(X)=\colim_n \Db(X_{1_n})$, where $X_{1_n}$ are the thickenings of $X_1$ in $X$. Therefore, we need to understand the kernels of the functors $\pi^E_*\colon \cD_n\coloneqq\Db(Z'_n)\times_{\BimE}\Db(X_1)\to \Db(X_{1_n})$, which fit into the following commutative diagram:

\begin{center}
\begin{tikzcd}
{\cD_1} \arrow[d,"\pi_{1\ast}^E"] \arrow[r] & {\cdots} \arrow[r] & {\cD_n} \arrow[d,"\pi_{n\ast}^E"] \arrow[r, "J_{n,n+1}"] & {\cD_{n+1}} \arrow[d,"\pi_{n+1\ast}^E"] \arrow[r] & {\cdots} \arrow[r] & {\cD_{Z'}} \arrow[d,"\pi_{\ast}^E"] \\
{\Db(X_{1})} \arrow[r]           & {\cdots} \arrow[r] & {\Db(X_{1_{n}})} \arrow[r]           & {\Db(X_{1_{n+1}})} \arrow[r]           & {\cdots} \arrow[r] & {\Db_{X_1}(X)}     \end{tikzcd}
\end{center}
     where the horizontal arrows are the natural dg-functors induced by the inclusions.  

     The functor $\pi_{1\ast}^E\colon\Db(Z')\times_{\BimE}\Db(X_1)\to\Db(X_1)$ sends $(F_{Z'},F_1,\eta)$ to $\Cone(j_{1\ast}F_{Z'}\xrightarrow{\eta} F_1)$. Moreover, every object $(F_{Z'},F_1,\eta)$ of $\cD_1$ fits into a triangle
\begin{equation}
\kappa_1'(F_{Z'})\coloneqq(F_{Z'},j_{1\ast}F_{Z'},1_{j_{1\ast}F_{Z'}})\to(F_{Z'},F_1,\eta)\to (0,\Cone(j_{1\ast}F_{Z'}\xrightarrow{\eta} F_1),0)
\end{equation}     
     which yields a semiorthogonal decomposition $\cD_1=\langle\Db(X_1),\kappa'_1(\Db({Z'}))\rangle$ (see \cite[Lemma 8.18]{efimov2020homotopy}), where $\Db(X_1)$ is embedded in $\cD_1$ via $F_1\mapsto(0,F_1,0)$ and the action of $\kappa'_1$ on morphisms is the natural one. Then $\pi^E_{1\ast}$ is just the projection, so its kernel is $\kappa'_1(\Db(Z'))$.

     The next step requires understanding the thickenings. Let $T$ be a non-reduced scheme. Kuznetsov and Lunts constructed a categorical resolution of $T$ using Auslander algebras \cite{kuznetsov2015categorical}. Later, Efimov proved that for such a construction the functor from the resolution of $T$  to $\Db(T)$  is a localization and described its kernel \cite[Section 8.1]{efimov2020homotopy}. This is the key tool for the induction. One can think of the $(n+1)$-th thickening as a square-zero thickening of the $n$-th one. For square-zero thickenings, one applies the Auslander-type construction, which admits a decomposition into two copies of the base \cite[Section 8.1]{efimov2020homotopy}, giving rise to a diagram:
\begin{center}
    \begin{tikzcd}
        {\cD_{n+1}} \arrow[d, "\pi^E_{n+1\ast}"] & {\cD(\cA)=\langle\cD_n,\cD_n\rangle} \arrow[l,"\rho"]\arrow[d,"\widetilde{\pi^E_{n+1\ast}}"] \\
        {\Db(X_{1_{n+1}})} &  {\cD(\cA')=\langle \Db(X_{1_n}),\Db(X_{1_n})\rangle}\arrow[l,"\rho'"]
\end{tikzcd}
\end{center}
where the horizontal arrows are localizations whose kernels are described in \cite[Proposition 8.2]{efimov2020homotopy}. Moreover, the right vertical arrow restricts componentwise to $\pi_{n\ast}^E$ and hence, after a diagram chase, one can understand the generators of the kernel of $\pi^E_{n+1\ast}$ in terms of the kernel of $\pi^E_{n\ast}$. This is done in detail in \cite[Lemma 8.19]{efimov2020homotopy}, where it is shown that $\ker \pi^E_{n+1\ast}$ is generated by $J_{n,n+1}(\ker\pi^E_{n\ast})$.

Now, taking $\kappa'_1(F)=(F,j_{1\ast}F,1_{j_{1\ast}F})$ and passing to the colimit, we see that the first component is sent to $j'_{\ast}F$ and $1_{j_{1\ast}F}$ is precomposed with the counit $j'^\ast j'_{\ast}\to \id$, so we get $\eta_F^{can}$. Hence we arrive at the functor $\kappa'$ of the statement.     
\end{remark}
 
In order to transfer this result to our case, we prove the existence of an equivalence $\operatorname{pr}\colon\mathbf D^{\mathrm b}(X')\times_{\BimE}\mathbf D^{\mathrm b}(X_1)\simeq \fD_{part}^b$.

Note that, in the notation of Example \ref{KL_example}, $\fD_{part}^b$ is the gluing $\Db(X_1)\times_{\BimK} \Db(X')$. In Proposition~\ref{pr_is_an_eq} we constructed a functor
$$\operatorname{pr}\colon \Db(X')\times_{\BimE} \Db(X_1)\to \Db(X_1)\times_{\BimK} \Db(X')$$
sending $(F_{X'},F_1,\eta)$, where $\eta \in \Hom_{\Db(X_1)}(j_{1\ast}j'^*F_{X'},F_1)$, to $(\Cone(\eta),F_{X'}[1],\mu)$, where the gluing map $\mu\in \Hom_{\Db(X_1)} (\Cone(\eta),j_{1\ast}j'^*F_{X'}[1])$ is the canonical one from $\Cone(j_{1\ast}j'^*F_{X'}\to F_1)$ to $j_{1\ast}j'^*F_{X'}[1]$.

\begin{proposition}
\label{equivalence E-KL}
 Consider the diagram  
\[
\begin{tikzcd}[column sep=small, row sep=large]
  \mathbf D^{\mathrm b}(X')\times_{\BimE}\mathbf D^{\mathrm b}(X_1)
    \arrow[rr, "\operatorname{pr}"]
    \arrow[dr, "\pi^E_{\ast}"']
  & &
  \mathbf D^{\mathrm b}(X_1)\times_{\BimK}\mathbf D^{\mathrm b}(X')
    \arrow[dl, "\pi_{1\ast}"] \\
  & \mathbf D^{\mathrm b}(X). &
\end{tikzcd}
\]
Then the associated diagram of homotopy categories commutes.
\end{proposition}

\begin{proof}

Let $G=(G_1,G_{X'},\mu_G)$, where $\mu_G\colon G_1\to j_{1\ast}{j'}^{\ast}G_{X'}$.
For every $F\in\operatorname{Perf}(X)$, the adjunction $\pi^{\ast}_1\dashv\pi_{1\ast}$ identifies
$\operatorname{Hom}_{\bD(X)}(F,\pi_{1\ast}G)$ with $\operatorname{Hom}_{\cD^b_{part}}(\pi^{\ast}_1 F,G)$.
The formula for Hom-complexes in the gluing therefore gives a distinguished triangle
\[
  \operatorname{Hom}_{\bD(X)}(F,\pi_{1\ast}G)
  \longrightarrow
  \begin{gathered}
    \operatorname{Hom}_{\bD(X)}(F,i_{1\ast}G_1) \\
    \oplus \\
    \operatorname{Hom}_{\bD(X)}(F,i'_{\ast}G_{X'})
  \end{gathered}
  \xrightarrow{\ (i_{1\ast}\mu_G,\,-i'_{\ast}(u_{G_{X'}}))\ }
  \operatorname{Hom}_{\bD(X)}
  (F,i_{1\ast}j_{1\ast}{j'}^{\ast}G_{X'}).
\]
This triangle is natural in $F$. Since $\mathbf D(X)$ is the derived dg-category of modules over $\operatorname{Perf}(X)$, it gives the distinguished triangle
\[
  \pi_{1\ast}G
  \longrightarrow i_{1\ast}G_1\oplus i'_{\ast}G_{X'}
  \xrightarrow{\ (i_{1\ast}\mu_G,\,-i'_{\ast}(u_{G_{X'}}))\ }
  i_{1\ast}j_{1\ast}{j'}^{\ast}G_{X'}.
\]
Equivalently, we have the homotopy cartesian square
\[
\begin{tikzcd}[column sep=large, row sep=large]
  \pi_{1\ast}G \arrow[r] \arrow[d]
    & i'_{\ast}G_{X'} \arrow[d, "i'_{\ast}(u_{G_{X'}})"] \\
  i_{1\ast}G_1 \arrow[r, "i_{1\ast}\mu_G"']
    & i_{1\ast}j_{1\ast}{j'}^{\ast}G_{X'}.
\end{tikzcd}
\]
Since this square is also homotopy cocartesian, its vertical arrows induce a quasi-isomorphism between the cones of its horizontal arrows. Thus
\[
  \operatorname{Cone}(\pi_{1\ast}G\to i'_{\ast}G_{X'})
  \simeq i_{1\ast}\operatorname{Cone}(\mu_G).
\]
It follows that
\[
  \pi_{1\ast}G\simeq
  \operatorname{Cone}\!\left(
    i'_{\ast}G_{X'}\longrightarrow i_{1\ast}\operatorname{Cone}(\mu_G)
  \right)[-1],
\]
where the arrow is the composition of $i'_{\ast}(u_{G_{X'}})$ with the canonical map $i_{1\ast}j_{1\ast}{j'}^{\ast}G_{X'}\to i_{1\ast}\operatorname{Cone}(\mu_G)$.

As in the proof of Proposition \ref{pr_is_an_eq}, let $\eta$ be the first map in the distinguished triangle
\[
  j_{1\ast}{j'}^{\ast}G_{X'}[-1]
  \xrightarrow{\ \eta\ }
  \operatorname{Cone}(\mu_G)[-1]
  \longrightarrow G_1
  \xrightarrow{\ \mu_G\ } j_{1\ast}{j'}^{\ast}G_{X'}.
\]
Then $-\eta[1]$ is the canonical map $j_{1\ast}{j'}^{\ast}G_{X'}\to\operatorname{Cone}(\mu_G)$. Consider the object
$(G_{X'}[-1],\operatorname{Cone}(\mu_G)[-1],\eta)$. The arrow defining $\pi^E_{\ast}$ on this object is
\[
  i_{1\ast}\eta\circ i'_{\ast}(u_{G_{X'}[-1]})
  =-\bigl(i_{1\ast}(-\eta[1])\circ i'_{\ast}(u_{G_{X'}})\bigr)[-1].
\]
Since $\operatorname{Cone}(-f[-1])\simeq\operatorname{Cone}(f)[-1]$, the formula above for $\pi_{1\ast}G$ gives
\[
  \pi^E_{\ast}\bigl(G_{X'}[-1],\operatorname{Cone}(\mu_G)[-1],\eta\bigr)
  \simeq \pi_{1\ast}G.
\]

Now take $G=\operatorname{pr}((E',E_1,\eta_E))$. Then $G_{X'}=E'[1]$ and $\mu_G$ is the canonical map $\operatorname{Cone}(\eta_E)\to j_{1\ast}{j'}^{\ast}E'[1]$. Rotating the dg cone triangle back identifies $\operatorname{Cone}(\mu_G)[-1]$ with $E_1$ and $\eta$ with $\eta_E$. This identification is natural in $(E',E_1,\eta_E)$ by functoriality of the dg cone construction. We therefore obtain a natural isomorphism $\pi_{1\ast}\circ\operatorname{pr}\simeq\pi^E_{\ast}$ on the homotopy categories.    
\end{proof}

\begin{proof}[Proof of Proposition \ref{kernel of D+}]
    Combining Propositions \ref{thm: efimov} and \ref{equivalence E-KL}, we see that the image of $\kappa\circ(-\otimes\cN^\vee_{Z'/X'})[2]\simeq \operatorname{pr}\circ\kappa'$ generates the kernel. Since $(-\otimes\cN^\vee_{Z'/X'})[2]$ is an autoequivalence of $\Db(Z')$, the image of $\kappa$ also generates the kernel.
\end{proof}

\begin{remark}
    We observe that the functor $\kappa\colon\Db(Z')\to \cD^b_{part}$ is $t$-exact with respect to the canonical $t$-structure on $\Db(Z')$ shifted by 1 and $\tau_\cD$. We prove in Proposition \ref{kernel of D+ is spherical} that $\kappa$ is a spherical functor; in the case of isolated singularities, this exactness shows that the corresponding spherical object belongs to the heart of a $t$-structure.
\end{remark}


Since $\pi_\ast\simeq\pi_{1\ast}\circ\pi_{2\ast}$ (see diagram \eqref{Pyramid}), we have $\ker(\pi_\ast)=\pi_{2\ast}^{-1}(\ker(\pi_{1\ast}))$. To describe this kernel, we use the following result on the fibers of Verdier localizations.

\begin{lemma}
\label{prop: preimage}
    Let $\pi\colon\cC\to\cD$ be a functor between triangulated categories which is a localization. Let $d\in\cD$ and $c\in\cC$ be such that $\pi(c)\simeq d$. Then $\pi^{-1}(d)\subset\langle (c,\ker \pi)\rangle_{tr}$, where $\langle-\rangle_{tr}$ denotes triangulated  generation.
\end{lemma}
\begin{proof}
    Consider $c,c'\in\cC$ such that $\pi(c)\simeq\pi(c')\simeq d$. By the description of isomorphisms in a Verdier quotient, this means that there exists a roof $c\xleftarrow{s} z \xrightarrow{l} c'$ such that $\Cone(s),\Cone(l)\in\ker\pi$. Therefore $c'\in\langle(c,\ker \pi)\rangle_{tr}$.
\end{proof}

Let $X=\bigcup_{i=1}^rX_i$ be a simple normal crossing variety without triple intersections. For $i<j$, we put $Z_{ij}\coloneqq X_i\cap X_j$ and $X_{ij}\coloneqq X_i\cup_{Z_{ij}}X_j$; the $Z_{ij}$ are pairwise disjoint. By Remark~\ref{rmk: no triple intersection}, the subcategory $\cD_{ij}\coloneqq\langle\Db(X_i),\Db(X_j)\rangle\subset\cD$ is identified with the crepant categorical resolution of $X_{ij}.$ Let 
\[\kappa_{ij}\colon\Db(Z_{ij})\to\cD_{ij}\]
be  the functor $\kappa$ of Proposition~\ref{kernel of D+} for the snc variety $X_{ij}$. We will abuse  notation and  sometimes use the same notation for the composition of $\kappa_{ij}$ with the inclusion $\cD_{ij}\subset \cD$.

\begin{theorem}
\label{kernel n components}
    Let $X=\bigcup_{i=1}^rX_i$ be a simple normal crossing variety without triple intersections and let $\pi^\ast\colon\Perf(X)\to\cD$  be its crepant categorical resolution. Then the kernel of $\pi_\ast$ is generated by the image of the functor 
    $$\bigoplus_{i< j}\kappa_{ij}\colon\bigoplus_{i< j}\Db(Z_{ij})\to\cD.$$    
\end{theorem}

\begin{proof}
    We proceed by induction on the number of components and use diagram \eqref{Pyramid}
    :
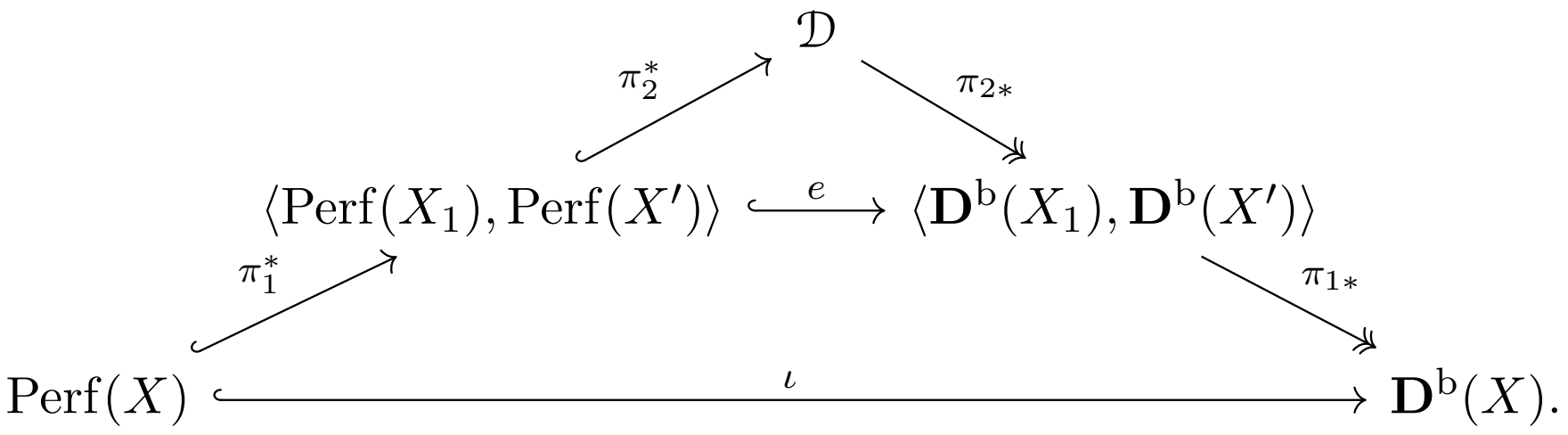
    \begin{equation*}
\begin{tikzcd}[column sep=0.5em]
        &                                      & {\cD} \arrow[rd, two heads, "\pi_{2\ast}"] &                          &    \\
                    & {\langle \Perf(X_1),\Perf(X')\rangle} \arrow[ru, hook, "\pi_{2}^\ast"] \arrow[rr, hook, "e"] &                          & {\langle \Db(X_1),\Db(X')\rangle} \arrow[rd, two heads, "\pi_{1\ast}"] &    \\
{\Perf(X)} \arrow[ru, hook, "\pi_{1}^\ast"] \arrow[rrrr, hook,"\iota"]&                                      &                          &                          & {\Db(X).}
\end{tikzcd}
\end{equation*}
Recall that in the proof of Theorem~\ref{thm: t-structure} we showed that $\pi_{2\ast}$ is $t$-exact with respect to the glued $t$-structures on $\cD$ and $\cD_{part}^b=\langle \Db(X_1),\Db(X')\rangle$. Hence an argument similar to that of Corollary~\ref{corollary localization} shows that $\pi_{2\ast}$ is a Verdier localization; moreover, it is clear that $\ker \pi_{2\ast}=I_{2}(\ker\pi'_\ast)$.
Then, by Lemma \ref{prop: preimage}, it is enough to show that $\ker\pi_{2\ast}\subset K\coloneqq\langle \bigoplus_{\substack{i<j}} \kappa_{ij}(\Db(Z_{ij}))\rangle\subset\cD$ and that $\ker(\pi_{1\ast})\subset\pi_{2\ast}(K)$. The first condition holds by the induction hypothesis. 

By Proposition \ref{kernel of D+}, we have $\ker \pi_{1\ast}=\langle\kappa_{1,X'}(\Db(Z'))\rangle$, where $Z'\coloneqq X_1\cap X'$ and $\kappa_{1,X'}\colon\Db(Z')\to\cD_{part}^b$ is defined as in Proposition~\ref{kernel of D+}. Moreover, since $\pi_{2\ast}$ is a localization and $\ker \pi_{2\ast}\subset K$, the essential image $\pi_{2\ast}(K)\subset\cD_{part}^b$ is a thick subcategory; hence, if $\kappa_{1,X'}(\Db(Z'))\subset \pi_{2\ast}(K)$, then $\ker(\pi_{1\ast})\subset\pi_{2\ast}(K)$.

Since $Z'=\bigsqcup_{1<j} Z_{1j}$, the functor $\kappa_{1,X'}$ splits into the functors $\varepsilon_{1j}\coloneqq \kappa_{1,X'}|_{\Db(Z_{1j})}\colon \Db(Z_{1j})\to\cD_{part}^b$. Finally, we show that $\pi_{2\ast}\kappa_{1j}(F)\simeq \varepsilon_{1j}(F)$ for every $F\in\Db(Z_{1j})$. Their projections onto the first semiorthogonal component of $\cD^b_{part}$ agree. For the second ones, Remark~\ref{rmk: generalized pi_ast} applied to $X'$ gives, for $j>1$ and $G\in\Db(X_j)$, an isomorphism $\pi'_{\ast} I_j'(G)\simeq i_{j\ast}\bigl(G\otimes\cO_{X_j}(-\sum_{1<l<j} Z_{lj})\bigr)\in\Db(X')$, where $i_j\colon X_j\to X'$ is the inclusion, and this twist is trivial in a neighborhood of $Z_{1j}$, since there are no triple intersections. Moreover, the respective gluing morphisms are identified by the construction of $\pi_{2\ast}$ in Lemma~\ref{lem: pi2 lower star}. This shows that $\varepsilon_{1j}(F)\simeq\pi_{2\ast}\kappa_{1j}(F)$ and hence $\ker\pi_\ast\subset K$.

On the other hand, since for $1<i<j\leq r$ we have that $\pi_{2\ast}\kappa_{ij}=0$  and $\pi_{2\ast}\kappa_{1j}(F)\simeq \varepsilon_{1j}(F)\in\ker\pi_{1\ast}$ for all $F\in\Db(Z_{1j})$, we obtain $K\subset \ker\pi_\ast$. Hence $K=\ker\pi_\ast$.
\end{proof}

\begin{remark}
    In Proposition \ref{kernel of D+ is spherical} we show that the functors $\kappa_{ij}$ are spherical.
\end{remark}

\section{Relative Serre functors}

We start this section by discussing some general aspects of $X$-linear categories, such as the existence of a relative Serre functor, which we relate to the global Serre functor when $X$ is Gorenstein. Later, we apply this to the resolution of snc varieties.

\subsection{Relative Serre functors and Gorenstein singularities}

Let $\cD$ be a smooth and proper $X$-linear category. Our goal is to relate the relative Serre functor $S_{rel}$ to the global Serre functor $S_\cD$. We first recall some definitions.

Let $\mathrm{Cat}_{\mathrm{st}}$ be the $\infty$-category of small idempotent-complete stable $\infty$-categories and exact functors. This category can be endowed with a natural symmetric monoidal structure (see \cite[\S2.2]{perry2019noncommutative}).

Now, let $X$ be a scheme of finite type over $k$. Using the dg-nerve, one can regard the dg-enhancement of the category of perfect complexes $\Perf(X)$ as an object of $\mathrm{Cat}_{\mathrm{st}}$. The derived tensor product of perfect complexes makes $\Perf(X)$ a commutative algebra object in $\mathrm{Cat}_{\mathrm{st}}$.

\begin{definition}(\cite[Definition~2.3]{perry2019noncommutative})
    Let us denote by $\mathrm{Cat}_X$ the $\infty$-category of modules over $\Perf(X)\in\operatorname{CAlg}(\mathrm{Cat}_{\mathrm{st}})$.
    An object $\fC\in\mathrm{Cat}_X$ is called an \emph{$X$-linear category}.
    A morphism $\fC_1\to\fC_2$ in $\mathrm{Cat}_X$ is an
    \emph{$X$-linear functor}.
\end{definition}

For a small stable $\infty$-category $\fC$, we denote by $\operatorname{Ind}(\fC)$ its Ind-completion, obtained by freely adjoining filtered colimits (see \cite[\S2.2]{perry2019noncommutative}). If $\mathcal A$ is a small pretriangulated idempotent-complete dg-category, then, via the dg-nerve, the Yoneda embedding induces an equivalence $\operatorname{Ind}(\mathcal A)\simeq\bD(\mathcal A)$. If $\fC$ is $X$-linear, then $\operatorname{Ind}(\fC)$ is naturally $\bD(X)$-linear \cite[\S2.3, after Definition~2.6]{perry2019noncommutative}.

Let $\fC$ be an $X$-linear category. Then for $F,G\in\fC$ there exists
a relative mapping object $\cHom_{/X}(F,G)\in\bD(X)$ characterized by
equivalences
\begin{equation}
\label{eq: mapping space}
    \Hom_{\bD(X)}(P,\cHom_{/X}(F,G))
    \simeq \Hom_{\operatorname{Ind}(\fC)}(F\otimes P,G)
\end{equation}
for any $P\in\bD(X)$. Here $-\otimes-\colon\operatorname{Ind}(\fC)\times\bD(X)\to\operatorname{Ind}(\fC)$
is the action functor given by the $\bD(X)$-linear structure on $\operatorname{Ind}(\fC)$ \cite[Section 2.3.1]{perry2019noncommutative}. 
Further, we will need the following lemma:

\begin{lemma}
\label{lemma: relative hom property}
    Let $F,G\in\fC$ and $H\in\Perf(X)$. Then 
    \begin{equation*}
        \cHom_{/X}(F\otimes H,G)\simeq \cHom_{/X}(F,G)\otimes H^\vee.
    \end{equation*}
\end{lemma}

\begin{proof}
    This follows since, for all $P\in\bD(X)$, we have 
    \begin{equation*}
        \Hom_\cD((F\otimes H)\otimes P,G)\simeq \Hom_{\bD(X)}(H\otimes P,\cHom_{/X}(F,G))\simeq\Hom_{\bD(X)}(P,\cHom_{/X}(F,G)\otimes H^\vee).
    \end{equation*}
    Hence $\cHom_{/X}(F,G)\otimes H^\vee$ satisfies the defining relation \eqref{eq: mapping space}.
    \end{proof}
    
\begin{definition}
    Let $\fC$ be an $X$-linear category. 
  We will say that an endofunctor $S_{rel}\colon\fC\to\fC$ is a
\emph{relative Serre functor for} $\fC$ if it is an $X$-linear
autoequivalence and there are natural equivalences
\begin{equation}\label{eq: definition relative serre}
    \CHom_{/X}(G,S_{rel}(F))
    \simeq\CHom_{\bD(X)}(\CHom_{/X}(F,G),\cO_X)
\end{equation}
for all objects $F,G\in\fC$.
\end{definition}

Note that Perry defines $S_{rel}$ only for $X$-linear categories which are proper over $X$, which means that, by definition, $\cHom_{/X}(F,G)$ lies in $\Perf(X)$ for all $F,G\in\fC$. However, we want to point out that, in principle, the relative Serre functor can exist in more general situations if $X$ is Gorenstein.

In fact, the crepant categorical resolution of an snc variety $X$ is not proper over $X$ in the sense of Perry. One checks that $\cHom_{/X}(\pi^\ast \cO_X, G)\simeq \pi_\ast G$, and therefore the relative mapping objects do not always lie in $\Perf(X)$, since $\pi_\ast$ is essentially surjective onto $\Db(X)$. On the other hand, it is natural to expect that a resolution, commutative or not, is proper over the base.  This motivates the following definition:

\begin{definition}
     Let $\fC$ be an $X$-linear category. Then $\fC$ is \emph{proper over $\Db(X)$} if $\cHom_{/X}(F,G)$ lies in $\Db(X)$ for all $F,G\in \fC$. 
 \end{definition}




The existence of the global Serre functor is known when $\cD$ is saturated, and it can be shown that, under some extra assumptions, this is also true for the relative Serre functor. For example, Perry also introduces the notion of smoothness over the base (\cite[Lemma 4.7]{perry2019noncommutative}) and shows:

\begin{proposition}[{\cite[Lemma 4.19]{perry2019noncommutative}}]
\label{prop: existence of relative}
   Let $\fC$ be a stable $\infty$-category which is smooth and proper over $X$. Then the relative Serre functor exists.
\end{proposition}

The next theorem shows the existence of the relative Serre functor under different conditions and describes it in terms of the global Serre functor.

\begin{theorem}
\label{thm: relation of serre functors}
    Let $\cD$ be an $X$-linear category proper over $\Db(X)$ with $X$ proper and Gorenstein. Assume that $\cD$ admits an $X$-linear Serre functor. Then the relative Serre functor $S_{rel}$ exists and is given by
    \begin{equation}\label{eq: relative and global serre}
        S_{rel}:=  S_\cD S_X^{-1}, 
    \end{equation}
    where $n\coloneqq\dim X$, $S_X^{-1}(-)\coloneqq (-\otimes \omega_X^\vee)[-n]$, and the tensor product denotes the action of $\Perf(X)$ on $\cD$. 
\end{theorem}

\begin{proof}
    Since $S_\cD$ is $X$-linear by assumption and $S_X^{-1}$ is also $X$-linear, so is $S_\cD S_X^{-1}$.
    It remains to prove that there are natural quasi-isomorphisms
\begin{equation*}
    \cHom_{/X}(G,S_\cD S_X^{-1}(F))\simeq \cHom_{\bD(X)}(\cHom_{/X}(F,G),\cO_X)
\end{equation*}
for all $F,G\in\cD$. By the characterization \eqref{eq: mapping space}, it suffices to show that, for all $P\in\bD(X)$,
\begin{equation*}
    \Hom_\cD(G\otimes P,S_\cD S_X^{-1}(F))\simeq\Hom_{\Db(X)}(P,\cHom_{\bD(X)}(\cHom_{/X}(F,G),\cO_X)).
\end{equation*}
Since $\Perf(X)$ compactly generates $\bD(X)$, it suffices to prove these isomorphisms for $P\in\Perf(X)$, provided that they are natural in $P$.

The left-hand side is isomorphic to $\Hom_\cD(S_X^{-1}(F),G\otimes P)^\vee$, and the right-hand side is
\begin{align*}
    &\Hom_{\Db(X)}(P,\cHom_{\bD(X)}(\cHom_{/X}(F,G),\cO_X))\simeq \Hom_{\Db(X)}(P\otimes \cHom_{/X}(F,G),\cO_X)\simeq\\
    &\simeq \Hom_{\Db(X)}(\omega_X^\vee[-n],P\otimes \cHom_{/X}(F,G))^\vee\simeq 
    \Hom_{\Db(X)}(\cO_X,P\otimes \cHom_{/X}(F\otimes \omega_X^\vee[-n] ,G))^\vee \simeq \\
   & \simeq \Hom_{\Db(X)}(P^\vee, \cHom_{/X}(F\otimes \omega_X^\vee[-n] ,G))^\vee\simeq \Hom_\cD((F\otimes \omega_X^\vee[-n])\otimes P^\vee, G)^\vee 
\end{align*}
where we have used the tensor-hom adjunction, Grothendieck duality and Lemma \ref{lemma: relative hom property}. Note that $\cHom_{\bD(X)}(E,\cO_X)\in\Db(X)$ for $E\in\Db(X)$, since $\cO_X$ has a finite injective resolution, $X$ being Gorenstein. Since all the involved isomorphisms are natural, this concludes the proof.
\end{proof}

\begin{remark}
\label{rmk: Sd X-linear}
It is natural to expect that the Serre functor $S_\cD$  should always be $X$-linear. Indeed, given $F,G\in\cD$ and $P\in\Perf(X)$, we have the chain of isomorphisms
    \begin{equation}
        \Hom_\cD(F,S_\cD(G\otimes P))\simeq\Hom_\cD(G\otimes P, F)^\vee\simeq\Hom_\cD(G,F\otimes P^\vee)^\vee\simeq\Hom_\cD(F,S_\cD(G)\otimes P)
    \end{equation}
   
which suggests that $S_\cD$ could be extended to an $X$-linear autoequivalence.
We describe it in detail in
\cite{GerpeShuklin}.
\end{remark}

Thus, if $\cD$ is proper over $\Db(X)$ and $X$ is Gorenstein, the conditions of relative smoothness and properness in Proposition \ref{prop: existence of relative}  can be relaxed to smoothness and properness over $k$. Moreover, this relation can also be understood in the other direction:

\begin{proposition}
    Let $\cD$ be an $X$-linear category with $X$ proper and Gorenstein. Assume that $\cD$ is proper and admits a relative Serre functor. Then it admits a global Serre functor, given by
    \begin{equation}
        S_\cD\coloneqq S_{rel}S_X.
    \end{equation}
\end{proposition}
\begin{proof}
    The functor $S_{rel}S_X$ is clearly an autoequivalence of $\cD$. Given $F,G\in\cD$, the relative Serre functor gives natural quasi-isomorphisms
    \begin{equation}
         \CHom_{/X}(G,S_{rel}S_X(F))\simeq\CHom_{\Db(X)}(\CHom_{/X}(S_X(F),G),\cO_X)\simeq \CHom_{\Db(X)}(\CHom_{/X}(F,G),S_X(\cO_X)).
    \end{equation}
    Now, taking $P=\cO_X$ in \eqref{eq: mapping space}, one observes that the global sections of the relative mapping object recover the morphisms in $\cD$. Taking global sections, we then obtain natural isomorphisms
    \begin{equation}
        \Hom_\cD(G,S_{rel}S_X(F))\simeq\Hom_\cD(F,G)^\vee
    \end{equation}
    concluding the proof.
\end{proof}

\subsection{Relative Serre functors and simple normal crossing varieties}
In this subsection we show the existence of the relative Serre functor for the crepant categorical resolution of snc varieties.

\begin{proposition}    
Let $X=\bigcup_{i=1}^rX_i$ be a simple normal crossing variety  and let $\cD$ be its crepant categorical resolution. Then $\cD$  is proper over $\Db(X)$.
\end{proposition}

\begin{proof}
We argue by induction on the number of components. The base case $X=X_1$ is clear.

Now let $X=\bigcup_{i=1}^r X_i$ and $i'\colon X'\coloneqq \bigcup_{i=2}^r X_i\to X$. Let $\cD'$ be the crepant categorical resolution of $X'$ and $\cHom_{/X'}(-,-)$ be the relative mapping object associated with it. We show that, for all $F,G\in\cD$, the complex $\cHom_{/X}(F,G)$ fits into the triangle
\begin{equation}\label{eq: hom/X}
       \CHom_{/X}(F,G)\rightarrow 
    \substack{i_{1\ast}\CHom_{\Db(X_1)}(F_1,G_1)\\\oplus \\i'_{\ast}\cHom_{/X'}(F',G')}\xrightarrow{(\mu_G,-\mu_F)}i_{1\ast}\CHom_{\Db(X_1)}(F_1,j_{1\ast}j'^\ast \pi'_\ast G').
\end{equation}

Given $P\in\Perf(X)$, we apply $\Hom_{\Db(X)}(P,-)$ to this triangle and, by adjunction, obtain that $\Hom_{\Db(X)}(P,\cHom_{/X}(F,G))$ is a homotopy fiber of the upper row of the commutative diagram
\[
\begin{tikzcd}[column sep=large]
\substack{\Hom_{\Db(X_1)}(i_1^\ast P,\CHom_{\Db(X_1)}(F_1,G_1))\\ \oplus \\ \Hom_{\Db(X')}(i'^\ast P,\cHom_{/X'}(F',G'))}
  \arrow[r, "{(\mu_G,-\mu_F)}"] \arrow[d, "\wr"']
& \Hom_{\Db(X_1)}(i_1^\ast P,\CHom_{\Db(X_1)}(F_1,j_{1\ast}j'^\ast \pi'_\ast G')) \arrow[d, "\wr"] \\
\substack{\Hom_{\Db(X_1)}(F_1\otimes i_1^\ast P,G_1)\\ \oplus \\ \Hom_{\cD'}(F'\otimes i'^\ast P,G')}
  \arrow[r, "{(\mu_G,-\bar{\mu}_F)}"]
& \Hom_{\Db(X_1)}(F_1\otimes i_1^\ast P,j_{1\ast}j'^\ast \pi'_\ast G').
\end{tikzcd}
\]
The vertical quasi-isomorphisms are given by the tensor-hom adjunction on the right-hand term and on the upper summand of the left-hand term, and by \eqref{eq: mapping space} on the lower summand; they are natural in $P$. 
Hence the vertical arrows induce natural quasi-isomorphisms between the homotopy fibers of the two rows. By \eqref{eq:hom of gluing}, the homotopy fiber of the lower row is $\Hom_\cD(F\otimes P,G)$, so we obtain natural quasi-isomorphisms
\[
\Hom_{\Db(X)}(P,\cHom_{/X}(F,G))\simeq\Hom_\cD(F\otimes P,G).
\]
Since $\bD(X)$ is the derived dg-category of modules over $\Perf(X)$, this shows that the first term of \eqref{eq: hom/X} satisfies \eqref{eq: mapping space}, as desired. Finally, $\cHom_{/X}(F,G)\in\Db(X)$ since the other two terms in \eqref{eq: hom/X} lie in $\Db(X)$ by the induction hypothesis. 
\end{proof}

Note that $\cD$ is smooth and proper. So, modulo Remark \ref{rmk: Sd X-linear}, we have the following:   

\begin{corollary}\label{cor: Srel exists for snc}
    Let $X=\bigcup_{i=1}^rX_i$ be a simple normal crossing variety and $\cD$ its crepant categorical resolution. Then $\cD$ admits a relative Serre functor, given by $S_{rel}\simeq S_\cD S_X^{-1}$. 
\end{corollary}

\subsection{Global Serre functor for snc varieties with two components}

The construction of a Serre functor for the gluing of two smooth and proper categories $\cD=\langle \cD_1,\cD_2\rangle$ along a perfect bimodule was carried out in full generality by Alexeev and Kuznetsov in \cite[Thm. 2.14]{alexeev2025augmentations}. Since $\cD_1$ and $\cD_2$ are saturated, one has the following functors:
\begin{align*}
    \varphi^{12}\colon \cD_2\to\cD_1 \hspace{1cm}\text{\, such that\,}\hspace{1 cm}\Hom_{\cD_1}(F_1,\varphi^{12}(F_2))\simeq \varphi(F_2[-1],F_1)\\
    \varphi^{21}\colon\cD_1\to\cD_2 \hspace{1cm}\text{\, such that\,}\hspace{1 cm}\Hom_{\cD_2}(\varphi^{21}(F_1),F_2)\simeq \varphi(F_2[-1],F_1) 
\end{align*}
and with this notation they construct the Serre functor. Note that their description of the gluing and ours differ by a shift, which explains some differences in the formulation of the next theorem. We first recall a lemma needed for the theorem:

\begin{lemma}[{\cite[Lemma 2.12]{alexeev2025augmentations}}]
    \label{lem: eta morphism}
    In this setting, let $S_1$ and $S_2$ be the Serre functors of $\cD_1$ and $\cD_2$, respectively. Then there is a canonical morphism of functors 
    $$\zeta\colon \varphi^{12}S_2\varphi^{21} \to S_1.$$
\end{lemma} 

\begin{proof}
    We have the adjunction $\varphi^{12}\dashv S_2\varphi^{21}S_1^{-1}$. By Serre duality  and  the definitions of $\varphi^{12}$ and $\varphi^{21}$, we obtain natural quasi-isomorphisms  
    \begin{align*}
    \Hom_{\cD_1}(\varphi^{12}A,B)&\simeq\Hom_{\cD_1}(S_1^{-1}B,\varphi^{12}A)^\vee\simeq\varphi(A[-1],S_1^{-1}B)^\vee\\
    &\simeq\Hom_{\cD_2}(\varphi^{21}S_1^{-1}B,A)^\vee\simeq\Hom_{\cD_2}(A,S_2\varphi^{21}S_1^{-1}B),
    \end{align*}
    for  any $A\in\cD_2$ and $B\in\cD_1$. Then the counit of the adjunction precomposed with $S_1$ gives the canonical morphism $\zeta$.
\end{proof}

\begin{theorem}[{\cite[Thm. 2.14]{alexeev2025augmentations}}]
\label{thm: global serre functor}
    Let $\cD=\langle\cD_1,\cD_2\rangle$ be a gluing of two smooth and proper dg-categories along a perfect bimodule $\varphi$. Let $S_1$ and $S_2$ be the corresponding Serre functors. Given $F=(F_1,F_2,\mu_F)\in\cD$, consider the following data:
    \begin{align}
        &\bar{F}_1\coloneqq\Cone\left(\varphi^{12}(S_2(\varphi^{21}(F_1)))\xrightarrow{\zeta_{F_1}\oplus \varphi^{12}(S_2(\mu_F))}S_1(F_1)\oplus \varphi^{12}(S_2(F_2[1]))\right), 
        \\
        &\bar{F}_2\coloneqq \Cone\left(S_2(\varphi^{21}(F_1)) \xrightarrow{S_2(\mu_F)} S_2(F_2[1])\right)[-1],
    \end{align}
and 
\[\mu_{\bar{F}}=(\id, pr_2)\colon \bar{F_1}\to \varphi^{12}(\bar{F_2}[1]).\] 
Then 
    \begin{equation*}
        S_\cD(F_1,F_2,\mu_F)\simeq (\bar{F_1},\bar{F_2},\mu_{\bar{F}}).
    \end{equation*} 
\end{theorem}

    Now, let $X=X_1\cup_Z X_2$ be an snc variety with two components. Consider the morphism
 \[\zeta_{F_1}\in\Hom_{\Db(X_1)}(j_{1\ast}j_2^\ast j_{2\ast}j_1^\ast F_1[-1],F_1(-Z))\simeq\Hom_{\Db(Z)}(j_2^\ast j_{2\ast}j_1^\ast F_1,j_1^\ast F_1)\]
 corresponding to the counit $j_2^\ast j_{2\ast}\to\id$ under this quasi-isomorphism, and let
 \[\mu_F'\in \Hom_{\Db(X_2)}(j_{2\ast}j_1^\ast F_1[-1],F_2(-Z))\simeq \Hom_{\Db(X_1)}(F_1,j_{1\ast}j_2^\ast F_2)\]
 be the morphism associated with $\mu_F$. 

\begin{corollary}

    Let $X=X_1\cup_Z X_2$ be an snc variety with two components and let $\cD$ be its crepant categorical resolution. Given $F\in\cD$, its image under the Serre functor is quasi-isomorphic to the object described by:
        \begin{align}
        &S_{\cD}(F)_1=\Cone\left(j_{1\ast}j_2^\ast j_{2\ast}j_1^\ast F_1[-1]\xrightarrow{\zeta_{F_1}\oplus j_{1\ast}j_2^\ast \mu_F'}F_1(-Z)\oplus j_{1\ast}j_2^\ast (F_2(-Z))\right)\otimes i_1^\ast\omega_X[n]
        \\
        &S_{\cD}(F)_2=\Cone\left(j_{2\ast}j_1^\ast F_1[-1] \xrightarrow{\mu'_F} F_2(-Z)\right)\otimes i_2^\ast\omega_X[n]
    \end{align}
    and $\mu_{S_{\cD}(F)}=(\id, pr_2)\in\Hom_{\Db(X_1)}(S_{\cD}(F)_1,j_{1\ast}j_2^\ast S_{\cD}(F)_2)$. 

\end{corollary} 

\begin{proof}
    Observe that in this case
    \[\varphi^{12}= j_{1\ast}j_2^\ast[-1]\colon\Db(X_2)\to\Db(X_1) \text{ and } \varphi^{21}= j_{2!}j_1^\ast[1]\colon\Db(X_1)\to\Db(X_2).\] 
    Then use that $j_{2!}\simeq j_{2\ast}(-)\otimes \cO_{X_2}(Z)[-1]$.       
\end{proof}

\begin{remark}\label{eq: serre functor on kernel}
    Let $X=X_1\cup_ZX_2$ be an snc variety with two components. Then one can check that the global Serre functor acts on the generators of the kernel as follows:
\begin{equation}
    S_{\cD}(\kappa(F))\simeq\kappa(F\otimes \cN_{Z/X_1}^\vee\otimes\cN_{Z/X_2}^\vee\otimes \omega_Z[n+2]).  
\end{equation}
In particular, it  gives an alternative proof of weak crepancy. Indeed, one can apply  \cite[Lemma 5.8]{kuznetsov2025homologically}, since   $S_{\cD}\left(\ker \pi_{\ast}\right)= \ker \pi_{\ast}$.
\end{remark}

\subsection{Fair crepancy and the $d$-semistability condition}

Let $X=\bigcup_{i=1}^r X_i$ be a simple normal crossing variety without triple intersections and let $\cD$ be its crepant categorical resolution. We discuss how the relative Serre functor acts on the generators of the kernel introduced in Theorem \ref{kernel n components}. Recall that $\ker \pi_\ast$ is generated by the images of the functors
$$\Db(Z_{ij})\xrightarrow[]{\kappa_{ij}}\cD_{ij}\hookrightarrow \cD.$$

Moreover, $\cD$ admits a relative Serre functor $S_{rel}\simeq S_\cD S^{-1}_{X}$ by Corollary \ref{cor: Srel exists for snc}. The following results show how $S_{rel}$ acts on the generators of the kernel. Note that in the next lemma we abuse notation and omit the embedding $\cD_{ij}\subset\cD$.

\begin{lemma}\label{lem: local relative Serre}
   Let $X=\bigcup_{i=1}^r X_i$ be a simple normal crossing variety without triple intersections and let $\cD$ be its crepant categorical resolution. Let $\cD_{ij}\subset\cD$ be the crepant categorical resolution of $X_i\cup_{Z_{ij}}X_j$ and let $S_{rel}^{(ij)}$ be its relative Serre functor. Then $S_{rel}\kappa_{ij}(\bar{F})\simeq S_{rel}^{(ij)}\kappa_{ij}(\bar{F})$ for all $\bar{F}\in\Db(Z_{ij})$.
\end{lemma}
\begin{proof}
First note that, if $F=\kappa_{ij}(\bar{F})$ for some $\bar{F}\in\Db(Z_{ij})$, then $\cHom_{/X}(F,G)$ is supported on $Z_{ij}$ for every $G\in\cD$. Therefore $\cHom_{/X}(S_{rel}F,S_{rel}F)\simeq \cHom_{/X}(F,F)$ is also supported on $Z_{ij}$ and one can then deduce that $S_{rel}F$ lies in $\cD_{ij}$. 

    From Remark \ref{rem: linear structure} one can check that the action of $\Perf(X)$ on $\cD_{ij}$ is that of $\Perf(X_{ij})$ composed with $i_{ij}^\ast$, where $i_{ij}\colon X_{ij}\to X$. Hence, for $F,G\in\cD_{ij}$, we have $\cHom_{/X}(F,G)\simeq i_{ij\ast}\cHom_{/X_{ij}}(F,G)$.   Let $T\coloneqq X_{ij}\cap(\cup_{k\neq i,j}X_k)$, $F=\kappa_{ij}(\bar{F})$ for some $\bar{F}\in\Db(Z_{ij})$ and $G\in\cD_{ij}$. Then we have the chain of natural quasi-isomorphisms:
    \begin{align*}
       & \cHom_{/X}(G,S_{rel}^{(ij)}(F))\simeq i_{ij\ast}\cHom_{/X_{ij}}(G,S_{rel}^{(ij)}(F))\simeq i_{ij\ast}\cHom_{\bD(X_{ij})}(\cHom_{/X_{ij}}(F,G),\cO_{X_{ij}})\\
    &\simeq i_{ij\ast}\cHom_{\bD(X_{ij})}(\cHom_{/X_{ij}}(F,G),\cO_{X_{ij}}(-T))\simeq\cHom_{\bD(X)}(i_{ij\ast}\cHom_{/X_{ij}}(F,G),\cO_{X})\\
    &\simeq\cHom_{\bD(X)}(\cHom_{/X}(F,G),\cO_X)\simeq \cHom_{/X}(G,S_{rel}F).
    \end{align*}
    The third equivalence relies on the observation about the support of $\cHom_{/X_{ij}}(F,G)$ when $F=\kappa_{ij}(\bar{F})$ for some $\bar{F}\in\Db(Z_{ij})$ and the fourth equivalence follows from Grothendieck duality using that $i_{ij}^!\cO_X\simeq\cO_{X_{ij}}(-T)$. 

    Since $S_{rel}F$ lies in $\cD_{ij}$, the natural quasi-isomorphisms $\cHom_{/X}(G,S_{rel}^{(ij)}(F))\simeq \cHom_{/X}(G,S_{rel}F)$ give us natural isomorphisms $\Hom_{\cD_{ij}}(G,S_{rel}^{(ij)}(F))\simeq \Hom_{\cD_{ij}}(G,S_{rel}F)$ for all $G\in\cD_{ij}$.    Therefore we obtain that $S_{rel}\kappa_{ij}(\bar{F})\simeq S_{rel}^{(ij)}\kappa_{ij}(\bar{F})$.
\end{proof}

\begin{corollary}
\label{Relative in generatos}
Let $X=\bigcup_{i=1}^rX_i$ be a simple normal crossing variety without triple intersections and let $\cD$ be its crepant categorical resolution. Then the relative Serre functor acts as the shift by two on the generators of the kernel (given in Theorem \ref{kernel n components}) if and only if $\cN_{Z_{ij}/X_i}^\vee\otimes \cN_{Z_{ij}/X_j}^\vee\simeq \cO_{Z_{ij}}$ for all $1\leq i<j\leq r$. Therefore, if $\cD$ is fairly crepant, then the index is two and $X$ is $d$-semistable.
\end{corollary}
\begin{proof}
By Theorem \ref{kernel n components}, $\ker\pi_\ast$ is generated by the image of the functors $\kappa_{ij}\colon\Db(Z_{ij})\to\cD_{ij}\subset\cD$. One checks that, for any $E\in\Db(Z_{ij})$, $S_X^{-1}\kappa_{ij}(E)\simeq \kappa_{ij}(E\otimes \omega^\vee_{Z_{ij}}[-n])$, and the result then follows from Remark \ref{eq: serre functor on kernel} and Lemma \ref{lem: local relative Serre}.
\end{proof}

\begin{remark}
    The condition $\cN_{Z_{ij}/X_i}^\vee\otimes \cN_{Z_{ij}/X_j}^\vee\simeq \cO_{Z_{ij}}$  is Friedman's $d$-semistability condition \cite{friedman1983global}. It holds, for instance, when $X$ is the special fiber of a semistable degeneration.
\end{remark}

\begin{conjecture}
    Let $X=\bigcup_{i=1}^rX_i$ be a simple normal crossing variety without triple intersections and let $\cD$ be its crepant categorical resolution. If $X$ is $d$-semistable, then the resolution is fairly crepant.
\end{conjecture}

In Corollary \ref{Relative in generatos} we showed that, if $X$ is $d$-semistable without triple intersections, the relative Serre functor acts as a shift by $2$ on the generators of the kernel. However, this is not enough to conclude that $S_{rel|\ker\pi_\ast}\simeq[2]$ since we did not describe the action of the relative Serre functor at the level of morphisms.

\section{Categorical flop}\label{subsec: categorical flop}

As mentioned in Remark \ref{remartk: order of components}, the constructed resolution depends on the choice of an ordering of the components. It would be natural to expect that all orderings yield the same dg-category up to quasi-equivalence. In this section, we show that, in the case of two components, the two resulting categories are equivalent and related by a flop.

\begin{definition}{(\cite[Definition 4.1.1]{barbacovi2023flop})}\label{def: flop-flop diagram}
Let
\begin{equation}\label{eq: flop-flop diagram}
\mathcal{B}_-\xleftarrow{\ \alpha_-\ }\mathcal{A}\xrightarrow{\ \alpha_+\ }\mathcal{B}_+
\end{equation}
be a diagram of cocomplete triangulated categories and cocontinuous functors.
We call such a diagram  a \emph{flop-flop diagram} if
\begin{enumerate}
    \item[(i)] $\alpha_-$ and $\alpha_+$ have fully faithful left adjoints $\alpha_-^L\colon\mathcal{B}_-\hookrightarrow\mathcal{A}$ and $\alpha_+^L\colon\mathcal{B}_+\hookrightarrow\mathcal{A}$, respectively;
    \item[(ii)] the functors
    \[
    \Phi_+=\alpha_+\alpha_-^L\colon\mathcal{B}_-\to\mathcal{B}_+
    \quad\text{and}\quad
    \Phi_-=\alpha_-\alpha_+^L\colon\mathcal{B}_+\to\mathcal{B}_-
    \]
    are equivalences.
\end{enumerate}

Given a flop-flop diagram $\mathcal{B}_-\xleftarrow{\alpha_-}\mathcal{A}\xrightarrow{\alpha_+}\mathcal{B}_+$, we call the autoequivalences
\[
\Phi_+\Phi_-\colon\mathcal{B}_+\to\mathcal{B}_+
\quad\text{and}\quad
\Phi_-\Phi_+\colon\mathcal{B}_-\to\mathcal{B}_-
\]
the \emph{flop-flop autoequivalences}.
\end{definition}

We use the same terminology for small categories. We describe the flop-flop autoequivalence as the dual twist of a spherical functor and show that it coincides with the relative Serre functor on objects. These results can be seen as a generalization of Crossley's results \cite{crossley2026categorical} to proper varieties of arbitrary dimension.

We have three different blow-ups giving rise to three different categorical resolutions $\tilde{\cD},\cD_+$ and $\cD_-$. These are, respectively,

\begin{minipage}{0.33\textwidth}
\centering
\begin{tikzcd}
{Z \sqcup Z} \arrow[r, "j_1\sqcup j_2"] \arrow[d, "p"] & {X_1 \sqcup X_2} \arrow[d,"i_1 \sqcup i_2"] \\
{Z} \arrow[r, "t"]           & {X,}          
\end{tikzcd}
\end{minipage}
\begin{minipage}{0.33\textwidth}
\centering
\begin{tikzcd}
{Z} \arrow[r, "j_2"] \arrow[d, "j_1"] & {X_2} \arrow[d,"i_2"] \\
{X_1} \arrow[r, "i_1"]           & {X,}          
\end{tikzcd}
\end{minipage}
\begin{minipage}{0.33\textwidth}
\begin{tikzcd}
{Z} \arrow[r, "j_1"] \arrow[d, "j_2"] & {X_1} \arrow[d,"i_1"] \\
{X_2} \arrow[r, "i_2"]           & {X,}          
\end{tikzcd}
\end{minipage}
and the resolutions and their relations are described in the following diagram:

\begin{equation}
\label{diagram flop}
    \begin{tikzcd}
              & {\tilde{\cD}\coloneqq\langle \Db(Z),\begin{array}{c}\Db(X_1)\\ \Db(X_2)\end{array}\rangle} \arrow[ld,"\cQ",swap] \arrow[rd, "\cP"] \arrow[dd, "\pi"] &               \\
{\cD_+\coloneqq\langle\Db(X_1),\Db(X_2)\rangle} \arrow[rd,"\pi_+"] &                                     & {\langle\Db(X_2),\Db(X_1)\rangle \eqqcolon \cD_-.} \arrow[ld,"\pi_-", swap] \\
              & {\Db(X)}                                  &              
\end{tikzcd}
\end{equation}

An object of $\tilde{\cD}$ is a tuple $(F_Z, F_1,F_2,\mu_1, \mu_2)$ where $F_Z\in \Db(Z), F_1\in\Db(X_1), F_2\in\Db(X_2)$ and $\mu_i\in \Hom_{\Db(Z)}(F_Z, j_i^\ast F_i)$.

\subsection{Mutations}
We identify the categories $\cD_+$ and $\cD_-$ with subcategories of $\tilde{\cD}$. They appear as components of semiorthogonal decompositions obtained from the given one by mutations, and the functors $\cQ$ and $\cP$ become projections. The following are the mutations that produce $\cD_+$ as a component of a semiorthogonal decomposition (analogously for $\cD_-$):

\begin{align*}
    \label{eq: mutation one}
    \langle \Db(Z),\begin{array}{c}\Db(X_1)\\ \Db(X_2)\end{array}\rangle\rightsquigarrow \langle\bL_{\Db(Z)}\Db(X_1),\Db(Z),\Db(X_2)\rangle\rightsquigarrow\\
    \rightsquigarrow \langle\bL_{\bL_{\Db(Z)}\Db(X_1)}\Db(Z),\bL_{\Db(Z)}\Db(X_1),\Db(X_2)\rangle.
\end{align*}

\begin{lemma}
    The action of the left mutation $\bL_{\Db(Z)}\colon\tilde{\cD}\to\Db(Z)^\perp$ on $I_{1}\Db(X_1)$ is given by
    \begin{equation}
        (0,F_1,0,0,0)\mapsto (j_1^\ast F_1,F_1,0,\id,0)
    \end{equation}
    We use the notation $\cQ^\ast_{|\Db(X_1)}\colon\Db(X_1)\to \bL_{\Db(Z)}(\Db(X_1))\subset\tilde{\cD}$ for this new embedding of $\Db(X_1)$ in $\tilde{\cD}$.
\end{lemma}

 \begin{proof}
    We denote by $I_\ast$ the embedding of $\Db(Z)^\perp\simeq\Db(X_1)\oplus \Db(X_2)$ into $\tilde{\cD}$; using \eqref{eq:hom of gluing}, one checks that it sends $(G_1,G_2)\mapsto (j_1^\ast G_1 \oplus j_2^\ast G_2,G_1,G_2,pr_1,pr_2)$, where $pr_i$ denotes the projection onto $j_i^\ast G_i$.  Given $(G_1,G_2)\in\Db(X_1)\oplus\Db(X_2)$ we have the adjunction
    \begin{equation}
        \Hom_{\Db(X_1)\oplus\Db(X_2)}(I^\ast(0,F_1,0,0,0),(G_1,G_2))\simeq \Hom_{\tilde{\cD}}((0,F_1,0,0,0),I_\ast(G_1,G_2)),
    \end{equation}
     where the right-hand side is equal to $\Hom_{\Db(X_1)}(F_1,G_1)$. Hence we see that $I^\ast(0,F_1,0,0,0)\simeq(F_1,0)$. By definition, the mutation is the projection onto $\Db(Z)^\perp$, i.e.\ $\bL_{\Db(Z)}\coloneqq I_\ast I^\ast$. Therefore,
     \[\bL_{\Db(Z)}(0,F_1,0,0,0)\simeq(j_1^\ast F_1,F_1,0,\id,0).\]     
 \end{proof}
 
 \begin{remark}
 Using \eqref{eq:hom of gluing} for  $\tilde{\cD}$, one observes that the gluing bimodules of $\langle\Db(X_1),\Db(X_2)\rangle=\cD_+$ and the subcategory $\langle \bL_{\Db(Z)}\Db(X_1),\Db(X_2)\rangle\subset \tilde{\cD}$ are quasi-isomorphic. Hence, we can regard $\cD_+$ as a full subcategory of $\tilde{\cD}$ via an embedding functor $\cQ^\ast$ that sends $(F_1,F_2,\mu_F)$ to $(j_{1}^{\ast}F_1,F_1,F_2,\id,\mu_F)$, obtaining $\tilde{\cD}=\langle \bL_{\bL_{\Db(Z)}\Db(X_1)}\Db(Z),\cQ^\ast \cD_+\rangle $. Its right adjoint $\cQ$ is therefore the projection onto the second component of this semiorthogonal decomposition.     
 \end{remark}

\begin{lemma}
Let us denote by $\delta_+$ the fully faithful embedding of $\Db(Z)\simeq (\cQ^\ast\cD_+)^\perp\subset\tilde{\cD}$. Then $\delta_+$ is given by 
\begin{align*}
\centering
   F\mapsto (F,j_{1\ast}F(Z)[-1],0,\mu_F^{can},0),
\end{align*}
where $\mu_F^{can}$ is the map from Proposition \ref{kernel of D+}. 
\end{lemma}

\begin{proof}

We show that, for $\bar{G}\coloneqq (j_1^\ast G_1,G_1,G_2,\id,\mu)\in \cQ^\ast \cD_+$ and $\bar{F}\coloneqq \delta_+(F)$, we have $\Hom_{\tilde{\cD}}(\bar{G},\bar{F})=0$. From \eqref{eq:hom of gluing} we have:

\begin{equation}
\label{eq: mutation hom}
    \Hom_{\tilde{\cD}}(\bar{G},\bar{F}) \rightarrow  \substack{
\Hom_{\Db(Z)}(j_1^\ast G_1,F)\\
\oplus\\
\Hom_{\Db(X_1)}(G_1,j_{1\ast}F(Z)[-1])
} \xrightarrow{(\mu^{can},-\id)} \Hom_{\Db(Z)}(j_1^\ast G_1,j_1^\ast j_{1\ast}F(Z)[-1]). \end{equation}

Since the quasi-isomorphism $j_{1\ast}j_1^\ast j_{1\ast}F(Z)[-1]\simeq j_{1\ast}F(Z)[-1] \oplus j_{1\ast}F$ \cite[Cor. 11.4]{huybrechts2006fourier}
implies that the second arrow of \eqref{eq: mutation hom} is a quasi-isomorphism, we get the desired result.
\end{proof}

\begin{corollary}
    The resolution $\tilde{\cD}$ admits the semiorthogonal decompositions $$\tilde{\cD}=\langle \delta_+(\Db(Z)),\cQ^\ast\cD_+\rangle=\langle\delta_-(\Db(Z)),\cP^\ast\cD_-\rangle$$
    where $\delta_-$ and $\cP^\ast$ are constructed analogously to $\delta_+$ and $\cQ^\ast$.
\end{corollary}

One can check that the projection $\cQ$ acts as follows:
\begin{equation}
    \cQ(F_Z, F_1,F_2,\mu_1, \mu_2)\simeq(\Cone(j_{1\ast} F_Z[-1] \xrightarrow{\mu_1' } F_1(-Z)),F_2,(\mu_2,0)) 
\end{equation}
where $\mu_i'\in\Hom_{\Db(X_i)}(j_{i\ast} F_Z[-1],F_i(-Z))\simeq \Hom_{\Db(Z)}(F_Z,j_i^\ast F_i)$. Consequently, the flop and flop-flop functors act on objects by: 

\begin{equation}
\label{expression flop}
\cP\circ\cQ^\ast(F_1,F_2,\mu_F)\simeq\left(\Cone\left(j_{2\ast}j_1^\ast F_1[-1] \xrightarrow{\mu'_F} F_2(-Z)\right),F_1,(\id_1,0)\right)    
\end{equation}

\begin{equation}
\label{expression double flop}
\cQ\circ\cP^\ast\circ\cP\circ\cQ^\ast(F_1,F_2,\mu_F) \simeq \left(\Cone\left(j_{1\ast}j_2^\ast E[-1]\xrightarrow{(\zeta_{F_1},0)} F_1(-Z)\right),E,(\id_1,0)\right),
\end{equation}
where $E\coloneqq \Cone\Bigl(j_{2\ast}j_1^\ast F_1[-1] \xrightarrow{\mu'_F} F_2(-Z)\Bigr)$.

In what follows, we prove that this flop is an equivalence and relate the flop-flop functor to the relative Serre functor. For that, we construct a spherical functor and show that the flop corresponds to its dual twist.

\subsection{The spherical functor}

Note that the kernels of $\cQ$ and $\cP$ are $\delta_+(\Db(Z))$ and $\delta_-(\Db(Z))$, respectively. The images of $\delta_+$ and $\delta_-$ together generate the kernel of $\pi$. This motivates the construction of the functor in Proposition \ref{prop: spherical functor}; first, we introduce some functors that we will need: 

\begin{lemma}
    The adjoints $\delta_+^\ast$ and $\delta_+^!$ act on objects as follows:
    \[\delta_+^\ast(F_Z,F_1,F_2,\mu_1,\mu_2)\simeq\Cone(F_Z\xrightarrow{\mu_1}j_1^\ast F_1)\otimes \cN_{Z/X_1}^\vee[1];\]
    \[
    \delta_+^!(F_Z,F_1,F_2,\mu_1,\mu_2)\simeq\Cone(F_Z\xrightarrow{\mu_2}j_2^\ast F_2)[-1].
    \]
\end{lemma}
\begin{proof}
Given $G=(G_Z,G_1,G_2,\mu_1^G,\mu_2^G)\in\tilde{\cD}$, the object $\delta_+^!(G)\in\Db(Z)$ is characterized by the following distinguished triangles, for all $F\in\Db(Z)$:
\begin{equation}
    \Hom_{\Db(Z)}(F,\delta_+^!(G))\longrightarrow  \substack{
\Hom_{\Db(Z)}(F,G_Z)\\
\oplus\\
\Hom_{\Db(X_1)}(j_{1\ast}F(Z)[-1],G_1)
}\longrightarrow \substack{
\Hom_{\Db(Z)}(F,j_1^\ast G_1)\\
\oplus\\
\Hom_{\Db(Z)}(F,j_2^\ast G_2)
}
\end{equation}

where the right arrow is $(\mu_1^G\oplus \mu_2^G, -(\mu_F^{can}\oplus0))$ and we used that  \[\Hom_{\Db(X_1)}(j_{1\ast}F(Z)[-1],G_1)\simeq \Hom_{\Db(Z)}(F,j_1^\ast G_1).\]

Since this holds for every $F\in\Db(Z)$, one obtains \[\delta_+^!(G)\simeq\Cone(G_Z\xrightarrow{\mu_2^G}j_2^\ast G_2)[-1].\]

For $\delta_+^\ast(G)\in\Db(Z)$, the corresponding triangle is
\begin{equation}
    \Hom_{\Db(Z)}(\delta_+^\ast(G),F)\longrightarrow  \substack{
\Hom_{\Db(Z)}(G_Z,F)\\
\oplus\\
\Hom_{\Db(X_1)}(G_1,j_{1\ast}F(Z)[-1])
}\longrightarrow  
\Hom_{\Db(Z)}(G_Z,j_1^\ast j_{1\ast}F(Z)[-1]),
\end{equation}

where the right arrow is $(\mu_F^{can}, -\mu_1^G)$ and we used that  
$$\Hom_{\Db(Z)}(G_Z,j_1^\ast j_{1\ast}F(Z)[-1])\simeq \Hom_{\Db(Z)}(j_1^\ast j_{1\ast}G_Z,F).$$ 
 Hence we get the expression
\[\delta_+^\ast(G)\simeq\Cone(j_1^\ast j_{1\ast}G_Z\xrightarrow{1_{j_{1\ast}G}\oplus \mu'^G_1} G_Z\oplus j_1^\ast G_1(-Z)[1]),\] 
which one checks to be the desired one using the octahedral axiom. 
\end{proof}

\begin{proposition}
\label{prop: spherical functor}
    The functor $\Delta\coloneqq\delta_+\oplus\delta_-\colon\Db(Z)\oplus\Db(Z)\to \tilde{\cD}$ is spherical. 
    Moreover, restricting the associated dual twist $\cT$ to $\cD_+$, we obtain an equivalence $\cT_{|\cD_+}\colon \cD_+\to \cD_-$ which corresponds to the flop $\cP\circ\cQ^\ast$.
\end{proposition}

\begin{proof}
    By the two-out-of-four theorem \cite[Thm. 1.1]{anno2017spherical}, it is enough to check that:
    \begin{itemize}
        \item  the associated cotwist $\cC$ and dual cotwist $\cC'$ are quasi-inverse autoequivalences of $\Db(Z)\oplus\Db(Z)$;
        \item the cotwist identifies the adjoints: 
        \[\Delta^!\simeq \cC\circ\Delta^\ast[1].\]
    \end{itemize}
    Note that $\Delta^\ast=\delta_+^\ast\oplus\delta_-^\ast$, so
    $$\Delta^\ast\circ\Delta (F_1,F_2)=\left(\delta_+^\ast\delta_+(F_1)\oplus \delta_+^\ast\delta_-(F_2),\delta_-^\ast\delta_+(F_1)\oplus\delta_-^\ast\delta_-(F_2)\right)=(F_1\oplus \delta_+^\ast\delta_-(F_2),\delta_-^\ast\delta_+(F_1)\oplus F_2).$$
    Hence, we obtain $\cC'(F_1,F_2)=\left( \delta_+^\ast\delta_-(F_2)[1],\delta_-^\ast\delta_+(F_1)[1]\right)=\left(F_2\otimes\cN_{Z/X_1}^\vee[3],F_1\otimes\cN_{Z/X_2}^\vee[3]\right).$ 
    Analogously, one  obtains $\cC(F_1,F_2)=(F_2\otimes \cN_{Z/X_2}[-3],F_1\otimes \cN_{Z/X_1}[-3])$, which is its quasi-inverse.
    From the definitions, we have $\delta_+^!(\bar{F})\simeq\delta_-^\ast(\bar{F})\otimes\cN_{Z/X_2}[-2]$ for all $\bar{F}\in\tilde{\cD}$, which gives the required identification of the adjoints and proves that $\Delta$ is spherical. 

    Now we show that the autoequivalence $\cT$ restricts to an equivalence between $\cD_+$ and $\cD_-$.   We have the semiorthogonal decompositions $\tilde{\cD}=\langle \delta_+(\Db(Z)),\cQ^\ast\cD_+\rangle=\langle\delta_-(\Db(Z)),\cP^\ast\cD_-\rangle$ and hence $\delta^\ast_{+|\cD_+}=0$. Therefore, we have the triangle
\begin{equation}
    \cT_{|\cD_+}\rightarrow \id_{|\cD_+} \rightarrow  \delta_-\delta^\ast_{-|\cD_+}.
\end{equation}
    From this, we see that $\cT$ restricts to the projection onto $\cD_-$. Hence this functor recovers the flop $\cP\circ\cQ^\ast$.
\end{proof}

 We also have $\tilde{\cD}=\langle \cP^\ast \cD_-,\delta_+(\Db(Z))\rangle$ by \cite[Theorem 4.1.3]{barbacovi2023flop}, so the subcategories $\cQ^\ast \cD_+$ and $\cP^\ast\cD_-$ are equivalent via a mutation.

\begin{corollary}
    The flop-flop $\Phi\coloneqq \cQ\circ\cP^\ast\circ\cP\circ\cQ^\ast$ is an autoequivalence of $\cD_+$.
\end{corollary}

This allows us to prove the following:

\begin{proposition}
   The relative Serre functor for $\cD_+$ is isomorphic to the flop-flop on the level of objects.
\end{proposition}

\begin{proof}
One observes that the expression \eqref{expression double flop} and the relative Serre functor obtained from Theorem \ref{thm: relation of serre functors} coincide after applying the octahedral axiom to the cone

\begin{equation*}
    S_{rel}(F)_1=\Cone\left(j_{1\ast}j_2^\ast j_{2\ast}j_1^\ast F_1[-1]\xrightarrow{\zeta_{F_1}\oplus j_{1\ast}j_2^\ast \mu_F'}F_1(-Z)\oplus j_{1\ast}j_2^\ast (F_2(-Z))\right).
\end{equation*}
\end{proof}

Hence, we have described the relative Serre functor as the restriction to $\cD_+$ of the autoequivalence $\cT^2$. Finally, we establish a link between the relative Serre functor and the kernel of $\pi_+$:

\begin{proposition}
\label{kernel of D+ is spherical}
    The autoequivalence $\Phi$ is the dual twist associated with the spherical functor $\kappa\colon\Db(Z)\to\cD_+$ from Proposition \ref{kernel of D+}. 
\end{proposition}

\begin{proof}
    It is clear that $\kappa\simeq\cQ\circ\delta_-$. Moreover, one can write $\Phi=\cQ\circ \cT\circ \cQ^\ast$. Hence, from 
    \begin{equation}
        \cT\circ\cQ^\ast\to\cQ^\ast\to\delta_-\circ\delta_-^\ast \circ \cQ^\ast
    \end{equation}
    we obtain 
    \begin{equation}
        \Phi\to \cQ\circ\cQ^\ast\to\cQ \circ \delta_-\circ\delta_-^\ast\circ\cQ^\ast
    \end{equation}
    where $\cQ\circ\cQ^\ast\simeq \id_{\cD_+}$ and $\cQ \circ \delta_-\circ\delta_-^\ast\circ\cQ^\ast\simeq \kappa\circ\kappa^\ast$. The sphericity of $\kappa$ follows from \cite[Theorem 4.1.3]{barbacovi2023flop}.
\end{proof}

\section{The case of $\P^1_k\cup_{pt}\P^1_k$ }

In the particular case $X=\P^1_k\cup_{pt}\P^1_k$, we show that the crepant resolution $\cD$ is equivalent to the bounded derived category of finitely generated right modules over a noncommutative algebra $A$, which gives an  NCCR in the sense of Van den Bergh \cite{van2004non}.

\begin{proposition}\label{prop: two P^1}
    Let $X=\P^1_k\cup_{pt}\P^1_k$ be the union of two projective lines glued at a point and let $\cD$ be its crepant categorical resolution. Assume that $T_1$ and $T_2$ are tilting vector bundles on the respective copies of $\P^1_k$ which generate $\Db(\P^1_k)$. Then $T\coloneqq(T_1,T_2[1],0)\in\cD$ is a tilting object generating the whole category.
\end{proposition}

\begin{proof}
We first show that, for any $F=(F_1,F_2,\mu_F)\in \cD$, if $\Hom_\cD(T,F)=0$, then $F=0$. Since $T=(T_1,0,0)\oplus (0,T_2[1],0)$, we have 
 that $\Hom_\cD(T,F)=\Hom_\cD((T_1,0,0),F)\oplus \Hom_\cD((0,T_2[1],0),F)
$. Moreover,
$\Hom_\cD((0,T_2[1],0),F)=\Hom_{\Db(\P^1_k)}(T_2[1],F_2)$. Hence, if $\Hom_\cD(T,F)=0$, then $F_2=0$, since $T_2[1]$ generates $\Db(\P^1_k)$. If $F_2=0$, then $\Hom_\cD(T,F)=\Hom_{\Db(\P^1_k)}(T_1,F_1)$, and the same reasoning shows that $F_1=0$. Hence $F=0$.

To control the groups $\Hom_\cD^i(T,T)$ for $i\neq 0$, we use the long exact sequence
\begin{equation*}
    \cdots\rightarrow\Hom_{\Db(k)}^{i-1}(j_1^\ast T_1,j_2^\ast T_2[1])\rightarrow\Hom_{\cD}^i(T,T)\rightarrow\substack{\Hom_{\Db(\P^1_k)}^i(T_1,T_1)\\ \oplus \\ \Hom_{\Db(\P^1_k)}^i(T_2,T_2)}\rightarrow\cdots  .
\end{equation*}

Since $T_1$ and $T_2$ are locally free, the pullbacks are exact, and therefore, for dimension reasons, the first term vanishes for all $i\neq 0$. Moreover, the third term also vanishes for all $i\neq 0$, as $T_1$ and $T_2$ are assumed to be tilting objects.
\end{proof}

\begin{corollary}
        The category $\cD$ is equivalent to $\Perf(A)\simeq\Db(\operatorname{mod}-A)$, the bounded derived category of finitely generated right $A$-modules, where $A=\End_{\cD}(T)$.
\end{corollary}
\begin{proof}
    By \cite[Thm. 1.2]{IT13}, \cite[Thm. 3.8]{Kel06} we obtain $\cD\simeq\Perf(A)$. Since $\cD$ is smooth, $A$ is also smooth, and a finite-dimensional smooth algebra has finite global dimension. Hence, $\Perf(A)\simeq\Db(A)$.  
\end{proof}

\begin{remark}
    In the setting of Proposition \ref{prop: two P^1}, take $T_1=T_2=\cO_{\mathbb{P}^1_k}\oplus\cO_{\mathbb{P}^1_k}(1)$. Then $A$ is the path algebra of the following quiver with relations:

\[ A =k\left(\vcenter{\hbox{
    \begin{tikzpicture}[
      vertex/.style={circle, fill=black, inner sep=1.5pt},
      arrow/.style={-{Stealth}, thick}
    ]
      \node[vertex, label=left:$1$] (a) at (0,3) {};
      \node[vertex, label=left:$2$] (b) at (0,0) {};
      \node[vertex, label=right:$3$] (c) at (4,3) {};
      \node[vertex, label=right:$4$] (d) at (4,0) {};
    
      \draw[arrow, bend left=20] (a) to node[midway, left=16pt, fill=white, inner sep=2pt] {$x_0$} (b);
      \draw[arrow, bend right=20] (a) to node[right=15pt]{$x_1$}(b);
    
      \draw[arrow, bend left=20] (c) to node[left=16pt]{$y_0$}(d);
      \draw[arrow, bend right=20] (c) to node[right=15pt]{$y_1$} (d);
    
      
      \draw[arrow] (b) -- node[above,pos=0.5]{$l_{23}$} (c);
      
    \end{tikzpicture}}}\middle/ \hspace{0.2cm} 
    \begin{gathered}
    \displaystyle l_{23}x_0=l_{23}x_1\\
    \displaystyle y_0l_{23}=y_1l_{23}\\
    \end{gathered}
    \right).
    \]
\end{remark}

\printbibliography

\end{document}